\documentclass[12pt]{amsart}
\usepackage{amssymb,latexsym}
\usepackage{pdfsync}
\usepackage{color}

\newdimen\AAdi%
\newbox\AAbo%
\def\AAk#1#2{\s_etbox\AAbo=\hbox{#2}\AAdi=\wd\AAbo\kern#1\AAdi{}}%
\def\AAr#1#2#3{\s_etbox\AAbo=\hbox{#2}\AAdi=\ht\AAbo\raise#1\AAdi\hbox{#3}}%
\font\tenmsb=msbm10 at 12pt
\font\sevenmsb=msbm7 at 8pt
\font\fivemsb=msbm5 at 6pt
\newfam\msbfam
\textfont\msbfam=\tenmsb
\scriptfont\msbfam=\sevenmsb
\scriptscriptfont\msbfam=\fivemsb
\def\Bbb#1{{\tenmsb\fam\msbfam#1}}

\newcommand{\beq}{\begin{equation}}
\newcommand{\eeq}{\end{equation}}
\newcommand{\beqr}{\begin{eqnarray}}
\newcommand{\eeqr}{\end{eqnarray}}
\newcommand{\ba}{\begin{array}}
\newcommand{\ea}{\end{array}}

\usepackage[colorlinks=true,linkcolor=blue,citecolor=red,urlcolor=blue]{hyperref}

\DeclareMathOperator{\Arg}{Arg}

\begin{document}

\newtheorem{thm}{Theorem}
\newtheorem{lem}{Lemma}
\newtheorem{cor}{Corollary}
\newtheorem{rem}{Remark}
\newtheorem{pro}{Proposition}
\newtheorem{defi}{Definition}
\newtheorem{eg}{Example}
\newtheorem*{claim}{Claim}
\newtheorem*{thmA}{Theorem A}
\newtheorem*{thmB}{Theorem B}
\newtheorem{conj}[thm]{Conjecture}
\newcommand{\noi}{\noindent}
\newcommand{\dis}{\displaystyle}
\newcommand{\mint}{-\!\!\!\!\!\!\int}
\numberwithin{equation}{section}

\def \bx{\hspace{2.5mm}\rule{2.5mm}{2.5mm}}
\def \vs{\vspace*{0.2cm}}
\def\hs{\hspace*{0.6cm}}
\def \ds{\displaystyle}
\def \p{\partial}
\def \O{\Omega}
\def \o{\omega}
\def \b{\beta}
\def \m{\mu}
\def \l{\lambda}
\def\L{\Lambda}
\def \ul{u_\lambda}
\def \D{\Delta}
\def \d{\delta}
\def \k{\kappa}
\def \s{\sigma}
\def \ep{\epsilon}
\def \e{\varepsilon}
\def \a{\alpha}
\def \tf{\tilde{f}}
\def\cqfd{%
\mbox{ }%
\nolinebreak%
\hfill%
\rule{2mm} {2mm}%
\medbreak%
\par%
}
\def \pr {\noindent {\it Proof.} }
\def \rmk {\noindent {\it Remark} }
\def \esp {\hspace{4mm}}
\def \dsp {\hspace{2mm}}
\def \ssp {\hspace{1mm}}

\def\la{\langle}\def\ra{\rangle}

\def \u{u_+^{p^*}}
\def \ui{(u_+)^{p^*+1}}
\def \ul{(u^k)_+^{p^*}}
\def \energy{\int_{\R^n}\u }
\def \sk{\s_k}
\def \mo{\mu_k}
\def\cal{\mathcal}
\def \I{{\cal I}}
\def \J{{\cal J}}
\def \K{{\cal K}}
\def \OM{\overline{M}}

\def\n{\nabla}

\def\fk{{{\cal F}}_k}
\def\M1{{{\cal M}}_1}
\def\Fk{{\cal F}_k}
\def\Fl{{\cal F}_l}
\def\FF{\cal F}
\def\Gk{{\Gamma_k^+}}
\def\n{\nabla}
\def\uuu{{\n ^2 u+du\otimes du-\frac {|\n u|^2} 2 g_0+S_{g_0}}}
\def\uuug{{\n ^2 u+du\otimes du-\frac {|\n u|^2} 2 g+S_{g}}}
\def\sku{\sk\left(\uuu\right)}
\def\qed{\cqfd}
\def\vvv{{\frac{\n ^2 v} v -\frac {|\n v|^2} {2v^2} g_0+S_{g_0}}}
\def\vvs{{\frac{\n ^2 \tilde v} {\tilde v}
 -\frac {|\n \tilde v|^2} {2\tilde v^2} g_{S^n}+S_{g_{S^n}}}}
\def\skv{\sk\left(\vvv\right)}
\def\tr{\hbox{tr}}
\def\pO{\partial \Omega}
\def\dist{\hbox{dist}}
\def\RR{\Bbb R}\def\R{\Bbb R}
\def\C{\Bbb C}
\def\B{\Bbb B}
\def\N{\Bbb N}
\def\Q{\Bbb Q}
\def\Z{\Bbb Z}
\def\PP{\Bbb P}
\def\EE{\Bbb E}
\def\F{\Bbb F}
\def\G{\Bbb G}
\def\H{\Bbb H}

\def\div{\hbox{div}\,}

\def\lcf{{locally conformally flat} }

\def\circledwedge{\setbox0=\hbox{$\bigcirc$}\relax \mathbin {\hbox
to0pt{\raise.5pt\hbox to\wd0{\hfil $\wedge$\hfil}\hss}\box0 }}

\def\sss{\frac{\s_2}{\s_1}}

\date{\today}
\title[ Rigidity of Legendrian translators  ]{ Rigidity of Legendrian translating solitons }

\author{}

\author[Chang]{Shu-Cheng Chang}
\address{Shanghai Institute for Mathematics and Interdisciplinary Sciences, Shanghai,
200433, People's Republic of China
}
 \email{scchang@math.ntu.edu.tw}

\author[Qiu]{Hongbing Qiu}
\address{School of Mathematics and Statistics\\ Wuhan University\\Wuhan 430072,
China
 }
 \email{hbqiu@whu.edu.cn}

 \author[Zhang]{Liuyang Zhang}
\address{School of Mathematical Sciences, Chongqing University of Technology,  400054,  Chongqing, People's Republic of China
}
 \email{zhangliuyang@cqut.edu.cn}



\begin{abstract}

We study translating solitons of the Legendrian mean curvature flow in the contact
Euclidean space $\mathbb R^{2n+1}$. We first explain, in terms of the automorphism group
$\mathbb H^n \rtimes U(n)$ of the flat contact structure, why the vector field $V_0$
occurring in the soliton equation is a right-invariant vector field on the Heisenberg
group rather than a constant vector field, and why the velocity of the flow is
$H-2\theta\xi$. We then establish a Weitzenb\"ock formula for $|H|^2$ along a Legendrian
translating soliton, and deduce two rigidity theorems: a complete Legendrian translating
soliton with $\cos\theta\geq\delta>0$ and $|H|^2\geq\varepsilon|B|^2$, where
$\varepsilon>1-\delta$, must be an affine $n$-plane, and the same conclusion holds in the
limiting case $\varepsilon=1-\delta$ under a mild growth condition on
$(\cos\theta-\delta)^{-1}$. Finally we exhibit three explicit families of complete
non-planar Legendrian translating solitons, and use them to show that neither of the two
pinching hypotheses may be omitted.

\vskip12pt


\vskip8pt


\end{abstract}
\maketitle
\section{Introduction}

Legendrian submanifolds of Sasakian manifolds are the contact counterparts of Lagrangian
submanifolds of K\"ahler manifolds, and they arise naturally as the links of Lagrangian
cones. There is, however, an essential difference between the two settings as far as the
mean curvature flow is concerned. In the K\"ahler case the ordinary mean curvature flow
preserves the class of Lagrangian submanifolds, whereas for $n\geq1$ the class of
Legendrian submanifolds is \emph{not} preserved by $\p_t F = H$. Smoczyk \cite{Smo03}
showed that the flow which does preserve it is
\begin{equation}\label{eqn-int-lmcf}
\frac{\p F}{\p t} = H - 2\theta\,\xi ,
\end{equation}
now called the Legendrian mean curvature flow, where $\theta$ is the Legendrian angle and
$\xi$ is the Reeb vector field; the coefficient $2$ in \eqref{eqn-int-lmcf} is not a
normalisation but is forced by the requirement that the corresponding normal variation be
tangent to the space of Legendrian immersions. The flow has since been studied in
$\eta$-Einstein Sasakian manifolds by Chang, Han and Wu \cite{CHW24}, and Legendrian
submanifolds have been investigated from a related point of view by Sun and Sun
\cite{SS20}.

The Sasakian setting is not merely the odd-dimensional shadow of the K\"ahler one, and it
is worth saying at the outset which of its specific features bear on the problem treated
here. The first concerns the ambient spaces. The class in which \eqref{eqn-int-lmcf}
preserves the Legendrian condition, the $\eta$-Einstein Sasakian manifolds, is closed
under the $\mathcal D$-homothetic deformations
\begin{equation}\label{eqn-int-dhom}
\eta \longmapsto \kappa\,\eta, \qquad
\xi \longmapsto \kappa^{-1}\xi, \qquad
\overline g \longmapsto \kappa\,\overline g + (\kappa^{2}-\kappa)\,\eta\otimes\eta
\qquad (\kappa>0)
\end{equation}
of Tanno \cite{Tan68}, which alter the $\eta$-Einstein constants but not the condition
itself \cite{BGM06}. This is a one-parameter deformation of the ambient structure with no
K\"ahler counterpart, the only homotheties available there being the Riemannian ones, and
the Legendrian mean curvature flow is covariant under it: Lemma \ref{lem-Dhom} below shows
that \eqref{eqn-int-dhom} leaves the second fundamental form and the Legendrian angle of a
Legendrian submanifold unchanged and multiplies the velocity of \eqref{eqn-int-lmcf} by
$\kappa^{-1}$, so that the whole family is a single problem rather than a family of
problems. In particular the two pinching hypotheses of the theorems below are unaffected
by \eqref{eqn-int-dhom}.

The class itself is large. A positive $\eta$-Einstein structure becomes Sasaki--Einstein
after a suitable $\mathcal D$-homothety \cite{Tan68,BGM06}, and Sasaki--Einstein manifolds
exist in abundance, including infinite families in each odd dimension and structures on
exotic spheres; see \cite{BG08,Spa11}. Moreover a Sasakian structure need not be
quasi-regular: when the Reeb foliation has a non-closed leaf there is no K\"ahler orbifold
quotient at all \cite{BG08}, and hence no Lagrangian problem to which the Legendrian one
could be referred.

The second feature concerns the submanifolds. By the Legendrian neighbourhood theorem the
Legendrian submanifolds near a given one are the $1$-jet graphs of functions on it
\cite{Gei08}, whereas by Weinstein's theorem the Lagrangian submanifolds near a given one
are the graphs of closed $1$-forms \cite{MS17}. The local moduli space is thus a space of
functions rather than a space of closed forms, and carries no cohomological parameter. On
the Lagrangian side that parameter is real: for an isotopy of Lagrangian submanifolds with
normal velocity $V$ the $1$-form $\iota_V\omega|_{L}$ is closed, its class in
$H^1(L;\mathbb R)$ integrates to the flux of the isotopy, and the isotopy is Hamiltonian
precisely when the flux vanishes \cite{MS17}; for Lagrangian mean curvature flow this class
is the Maslov class, which is why the zero Maslov class hypothesis is the one under which
that flow is a Hamiltonian deformation. On the Legendrian side the corresponding $1$-form is
exact by construction: as recalled in \S\ref{ssec-soliton}, a normal variation
$W=f\xi+\Phi P$ preserves the Legendrian condition precisely when $P=c_0^{-1}\n f$, so that
every Legendrian deformation is generated by a single contact Hamiltonian $f$ and no flux
can obstruct it. The velocity of \eqref{eqn-int-lmcf} is the deformation with generating
function $f=-2\theta$, and \eqref{eqn-int-lmcf} accordingly reduces to a scalar parabolic
equation for the generating function \cite{Smo03}; the graphical description used in Lemma
\ref{lem-tg} and in Section \ref{sec-examples} is the global form of this in the flat model.
The flow \eqref{eqn-int-lmcf} does require the Legendrian angle to be a single-valued real
function, and Smoczyk showed that the vanishing of the Maslov class, which guarantees this,
is preserved along the flow \cite{Smo03}.

Finally, Legendrian geometry is where the singularity models of the Lagrangian flow live.
Legendrian submanifolds of a Sasaki--Einstein manifold are the links of Lagrangian cones in
the Calabi--Yau cone over it, and the minimal ones are the links of special Lagrangian cones
\cite{Has04}; the Type I blow-up limits of Lagrangian mean curvature flow with zero Maslov
class are unions of such cones \cite{Nev07}. The area functional under the Legendrian
constraint also carries a variational theory of its own: a monotonicity formula holds for
contact stationary Legendrian surfaces in the Heisenberg group \cite{Riv21}, min-max
constructions have been carried out for Legendrian surfaces in closed Sasakian $5$-manifolds
\cite{Riv26,PR24}, and Legendrian minimal submanifolds have been studied in
\cite{Le04,Kaj13}.

Self-similar solutions of \eqref{eqn-int-lmcf} are of particular interest, because they
model the singularities of the flow; Legendrian self-shrinkers in the contact Euclidean
space are studied in \cite{CWZ24}. Here the Lagrangian theory exhibits a distinctive
feature. On the one hand, finite time Type I singularities do not occur for almost
calibrated Lagrangian mean curvature flow (Chen and Li \cite{ChL04}, Wang \cite{Wan01}),
nor for Lagrangian mean curvature flow with zero Maslov class (Neves \cite{Nev07}); on the other hand,
finite time singularities do occur. The relevant blow-up limits are therefore of Type II,
that is, complete eternal solutions, and translating solitons are their principal models
(Neves and Tian \cite{NT13}). Consequently a rigidity theorem for translating solitons has
a definite meaning: it excludes them as singularity models under the stated hypotheses.
Results of this kind for Lagrangian translating solitons have been obtained by Li, Luo and
Sun \cite{LLS25}, by Luo and Qiu \cite{LQ26}, and by Qiu \cite{Qiu24b}, while non-trivial
examples, which show that such hypotheses are needed, were constructed by Joyce, Lee and
Tsui \cite{JLT10} and by Castro and Lerma \cite{CL12}.

The purpose of the present paper is to carry out the corresponding analysis for
\eqref{eqn-int-lmcf} in the flat model, namely the contact Euclidean space
$\mathbb R^{2n+1}$ equipped with the Sasakian structure \eqref{eqn-LeM1}. Following
\eqref{eqn-LeSh}, a Legendrian submanifold $\Sigma^n \subset \mathbb R^{2n+1}$ is a
\emph{Legendrian translating soliton} if
\begin{equation*}
H - 2\theta\,\xi = V_0{}^{N} ,
\end{equation*}
where $V_0$ is the vector field \eqref{eqn-LeSh1} determined by constants
$a_i, b_i, c \in \mathbb R$.

The field $V_0$ is not a constant vector field, and its vertical component is not
constant either. This is not an artifact of the coordinates. In Section
\ref{sec-motivation} we explain the reason: the flat contact structure \eqref{eqn-LeM1}
makes $\mathbb R^{2n+1}$ into the Heisenberg group $\mathbb H^n$, its automorphism group
splits as $\mathbb H^n \rtimes U(n)$ in exact parallel with
$\mathrm{Isom}(\mathbb C^n) = \mathbb R^{2n} \rtimes U(n)$, and $V_0$ is precisely the
right-invariant vector field which generates left translation by a one-parameter subgroup
of $\mathbb H^n$. It is therefore the exact counterpart of a constant vector, the
non-constant vertical term being the infinitesimal form of the central cocycle of the
group law, that is, a measure of the non-commutativity of $\mathbb H^n$.

Two things single out the contact Euclidean space among Sasakian manifolds. It is the
Sasakian space form of constant $\Phi$-sectional curvature $-3$ \cite{Bla02}, and it is the
model to which every Sasakian manifold degenerates under the rescaling adapted to
\eqref{eqn-int-lmcf}. Under \eqref{eqn-int-dhom} the $\Phi$-sectional curvature $c$ of a
Sasakian space form becomes $(c+3)/\kappa-3$ \cite{Tan68,Bla02}, so that letting
$\kappa\to\infty$ produces $\mathbb R^{2n+1}(-3)$ whatever $c$ was; the same holds for an
arbitrary Sasakian manifold dilated at one of its points, the limit always being the
Heisenberg group with its flat contact structure (cf.\ \cite{Riv26}). The Riemannian
homothety $\overline g\mapsto\kappa^{2}\overline g$, by contrast, does not rescale $\eta$
and is not a deformation of Sasakian structures at all; cf.\ Remark \ref{rem-cocycle}.

In the flat model the deformation \eqref{eqn-int-dhom} with $\kappa=\lambda^{2}$ is realised
by the anisotropic dilation
\begin{equation*}
\delta_\lambda(x,y,z) = (\lambda x,\ \lambda y,\ \lambda^{2}z), \qquad
\delta_\lambda^{*}\eta = \lambda^{2}\eta \qquad (\lambda>0),
\end{equation*}
an automorphism of the contact structure which is not an isometry and does not lie in
$\mathbb H^n\rtimes U(n)$. It is $\delta_\lambda$, and not the Euclidean dilation, which is
the parabolic rescaling appropriate to \eqref{eqn-int-lmcf} (Lemma \ref{lem-Dhom}). The
self-similar solutions of \eqref{eqn-int-lmcf} in $\mathbb R^{2n+1}$ accordingly fall into
two families: those self-similar with respect to $\delta_\lambda$, which are the
self-shrinkers arising as Type I blow-up limits \cite{CWZ23} and are studied in
\cite{CWZ24,CQZ25}, and those self-similar with respect to the left translations $\Psi_t$ of
$\mathbb H^n$, which are the translating solitons considered here and the models for Type II
blow-ups. Under $\delta_\lambda$ the translating soliton determined by $(a_i,b_i,c)$ is
carried to the one determined by $(a_i/\lambda,\, b_i/\lambda,\, c)$, so that the length of
$(a,b)$ may be normalised when it does not vanish. Translating solitons for the mean
curvature flow of hypersurfaces of the Heisenberg group, defined by means of its Killing
fields and with respect to the Riemannian rather than the contact structure, have been
classified under symmetry hypotheses by Pipoli \cite{Pip21}.

Our first result is a Weitzenb\"ock formula for the mean curvature of a Legendrian
translating soliton, proved in Section \ref{sec-weitz}. Writing
$\mathcal{L}_{II} = \Delta + \la V_0^{T}, \n\,\cdot\,\ra$ for the associated drift
Laplacian, we show in Lemma \ref{lem-1} that
\begin{equation*}
\mathcal{L}_{II}|H|^2 = 2|\n H|^2 - 2|H|^2 - 2|A^{H}|^2 .
\end{equation*}
Here $|\n H|^2 = |H|^2 + |\n^2\theta|^2$, the first summand being the contribution of the
$\xi$-component of $\n H$; it is this summand which cancels against $-2|H|^2$, leaving
$\mathcal{L}_{II}|H|^2 = 2|\n^2\theta|^2 - 2|A^{H}|^2$. The cancellation, which is what
makes the resulting Simons type inequality of Corollary \ref{cor-1} usable, is again a
consequence of the coefficient $2$ in \eqref{eqn-int-lmcf}.

In Section \ref{sec-rigidity} we use this to prove the following rigidity theorems, in
which $B$ denotes the second fundamental form.

\begin{thmA}
Let $\Sigma^n$ be a complete Legendrian translating soliton in the contact Euclidean space
$\mathbb R^{2n+1}$ with $\cos\theta \geq \d>0$ and $|H|^2 \geq \e|B|^2$, where
$\e>1-\d$. Then $\Sigma^n$ must be an affine $n$-plane.
\end{thmA}

\begin{thmB}
Let $\Sigma^n$ be a complete Legendrian translating soliton in the contact Euclidean space
$\mathbb R^{2n+1}$ with $\cos\theta>\d\geq0$ and $|H|^2 \geq (1-\d)|B|^2$, and suppose
that
\begin{equation*}
\lim_{R\to\infty}\ \sup_{\mathcal B_R(x_0)}\ \frac{(\cos\theta-\d)^{-1}}{\sqrt{R}} = 0 ,
\end{equation*}
where $\mathcal B_R(x_0)$ is the closed geodesic ball on $\Sigma^n$ of radius $R$ about $x_0$. Then
$\Sigma^n$ must be an affine $n$-plane.
\end{thmB}

Theorem A is Theorem \ref{thm-1} below, and Theorem B is Theorem \ref{thm-l2}; the latter
covers the limiting case $\e = 1-\d$ of the former, at the cost of a growth condition, and
is proved by means of a different family of auxiliary functions. A consequence for
Legendrian translating solitons of nonnegative scalar curvature is recorded in Corollary
\ref{cor-2}.

Finally, in Section \ref{sec-examples} we show that the two pinching hypotheses of Theorem
A are genuinely independent, and that neither may be omitted. We exhibit three explicit
families of complete embedded non-planar Legendrian translating solitons, verified
directly by means of the criterion of Proposition \ref{pro-criterion} and ordered by the
oscillation of their Legendrian angle. The first, a Legendrian analogue of the grim reaper
cylinder, satisfies $|H|^2 = |B|^2$ everywhere, so that the pinching condition holds with
the optimal constant $\e = 1$, while $\inf\cos\theta = 0$. The third is a family whose
Legendrian angle has arbitrarily small oscillation, so that $\cos\theta \geq \d$ holds for
any prescribed $\d<1$. Taken together (Proposition \ref{pro-sharp}), they show that
neither the pinching condition on $|H|^2$, even with the optimal constant, nor the almost
calibrated condition $\cos\theta \geq \d>0$ implies rigidity by itself. In particular neither hypothesis may simply be
deleted, and the Legendrian translating solitons which Theorem A excludes as singularity
models do exist once either one is dropped.


\vskip24pt

\section{Preliminaries}\label{sec-prelim}

We consider the standard contact Euclidean space $(\mathbb{R}^{2n+1},\eta
,\Phi ,\xi ,g)$ with coordinates $(x_{1},...,x_{n},y_{1},...,y_{n},z)$, take
the contact $1$-form 
\begin{equation}\label{eqn-LeM1}
	\eta =\frac{1}{2}dz-\frac{1}{4}\sum_{i=1}^{n}(y_{i}dx_{i}-x_{i}dy_{i}),
\end{equation}
the Reeb vector field $\xi =2\frac{\partial }{\partial z}$, the associated
metric 
\begin{equation*}
	g=\frac{1}{4}\sum_{i=1}^{n}(dx_{i}^{2}+dy_{i}^{2})+\eta \otimes \eta 
\end{equation*}%
and tensor 
\begin{equation*}
	\Phi =\sum_{i=1}^{n}(-dx_{i}\otimes \frac{\partial }{\partial y_{i}}%
	+dy_{i}\otimes \frac{\partial }{\partial x_{i}}+\frac{x_{i}}{2}dx_{i}\otimes 
	\frac{\partial }{\partial z}+\frac{y_{i}}{2}dy_{i}\otimes \frac{\partial }{%
		\partial z}).
\end{equation*}%
We choose an orthonormal frame $\{E_{i}\}_{i=1}^{2n+1}$: 
\begin{align*}
	& E_{i}=2\frac{\partial }{\partial x_{i}}+y_{i}\frac{\partial }{\partial z};
	\\
	& E_{n+i}=-2\frac{\partial }{\partial y_{i}}+x_{i}\frac{\partial }{\partial z%
	}; \\
	& E_{2n+1}=\xi=2\frac{\partial }{\partial z}
\end{align*}%
such that $\Phi (E_{i})=E_{n+i}$ and $\Phi (\xi )=0$. Equivalently,  the natural frame $\{\frac{\p}{\p x_i}, \frac{\p}{\p y_i}, \frac{\p}{\p z}\}_{i=1}^{n}$ can be expressed by  $\{E_{i}\}_{i=1}^{2n+1}$ as

\begin{equation}\label{eqn-LeM2}
	\frac{\p}{\p x_i} =\frac{1}{2}E_i - \frac{1}{4}y_i \xi,  \quad \quad  
	\frac{\p}{\p y_i} = -\frac{1}{2}E_{n+i} + \frac{1}{4}x_i\xi,  \quad \quad
	\frac{\p}{\p z} =\frac{1}{2}\xi.
\end{equation}
For the covariant derivatives of our frame $\{E_{i}\}_{i=1}^{2n+1}$, it follows from\cite{CWZ24}, that

\begin{pro}
	\begin{align}\label{eqn-covariant}
		\overline{\n}_{E_k} E_k =& 0, \quad k=1,\cdot\cdot\cdot, 2n+1, \\
		\overline{\n}_{E_{i}}E_{n+i} =&  \xi = - \overline{\n}_{E_{n+i}}E_{i}, \quad i=1,\cdot\cdot \cdot, n, \\
		\overline{\n}_{E_i}E_j =& - \overline{\n}_{E_j}E_i = 0, \quad |i-j|\neq n, \\
		\overline{\n}_{E_i}\xi =& - E_{n+i}, \quad \overline{\n}_{E_{n+i}}\xi =  E_{i}, \quad i=1,\cdot\cdot\cdot, n.
	\end{align} 
\end{pro}

\vskip12pt

Let $F:M^n\to\mathbb R^{2n+1}$ be a Legendrian immersion of an $n$-manifold $M^n$ into the contact Euclidean space $\mathbb R^{2n+1}$, and write $\Sigma^n=F(M^n)$.  
 Let $\overline{\n}, \n$ be the Levi-Civita connection on $\mathbb R^{2n+1}$ and $\Sigma^n$, respectively.
The second fundamental form $B$ of $\Sigma^{n}$ in $\mathbb{R}^{2n+1}$ is defined by
\[
B_{UW}:= (\overline{\n}_U W)^N
\]
for $U, W \in \Gamma(T\Sigma^n)$. We use the notation $( \cdot )^T$ and $(
\cdot )^N$ for the orthogonal  projections into the tangent bundle
$T\Sigma^n$ and the normal bundle $N\Sigma^n$, respectively. For $\nu \in
\Gamma(N\Sigma^n)$ we define the shape operator $A^\nu: T\Sigma^n \rightarrow T\Sigma^n$
by
\[
A^\nu (U):= - (\overline{\n}_U \nu)^T.
\]
Taking the trace of $B$ gives the mean curvature vector $H$ of $\Sigma^n$
in $\mathbb{R}^{2n+1}$ and
\[
H:= \hbox{trace} (B) = \sum_{i=1}^{n} B_{e_ie_i},
\]
where $\{ e_i \}$ is a local orthonormal frame field of $\Sigma^n$.

Since $\Sigma^n$ is Legendrian we have $\eta|_{\Sigma^n} = 0$ and hence
$d\eta|_{\Sigma^n} = 0$; as $d\eta(U, W) = -2\la \Phi U, W\ra$ for $U, W \in \ker\eta$, this
gives $\la \Phi U, W\ra = 0$ for $U, W \in \Gamma(T\Sigma^n)$, so that
\[
N\Sigma^n = \mathbb R\,\xi \oplus \Phi(T\Sigma^n).
\]
Moreover $\overline{\n}_U\xi = -\Phi U$ by \eqref{eqn-covariant}, whence
$\la B_{UW}, \xi\ra = U\la W, \xi\ra - \la W, \overline{\n}_U\xi\ra = \la \Phi U, W\ra$ and
therefore
\begin{equation}\label{eqn-Bxi}
\la B_{UW}, \xi \ra = 0 \quad\text{for } U, W \in \Gamma(T\Sigma^n);
\end{equation}
that is, $B$ takes its values in $\Phi(T\Sigma^n)$, and in particular $\la H, \xi\ra = 0$.

\vskip8pt

$\Sigma^n$ is said to be a  Legendrian translating soliton if it is a Legendrian submanifold satisfying
\begin{equation}\label{eqn-LeSh}
H-2\theta\xi = V_0{}^N,
\end{equation}
where 
\begin{equation}\label{eqn-LeSh1}
V_0 := \sum_i a_i\frac{\p}{\p x_i} + \sum_i b_i\frac{\p}{\p y_i} + \Big(c+\frac{1}{2}\big(\sum_i b_i x_i - \sum_i a_i y_i\big)\Big)\frac{\p}{\p z},
\end{equation}
and $a_i, b_i, c \in \mathbb R$ are constants.

\vskip8pt

The mean curvature vector $H$ of $\Sigma^n$ and the Legendrian angle $\theta$ satisfy
 \begin{equation}\label{eqn-LeSh3}
H=\Phi \n \theta.
\end{equation}

Let $a=(a_1, \cdots, a_n), b=(b_1,\cdots, b_n), x=(x_1,\cdots, x_n), y=(y_1, \cdots, y_n)$. Let
\[
\Psi(t)(x,y,z)= \Big(x+ta, y+tb, z+tc+\frac{t}{2}(b\cdot x -a\cdot y)\Big),
\]
its infinitesimal generator is the $V_0$ above. It satisfies
\[
\Psi^{*}_{t}dx_i=dx_i, \quad \Psi^{*}_{t}dy_i=dy_i, \quad \Psi^*_{t}dz = dz + \frac{t}{2}(b\cdot dx -a\cdot dy).
\]
It follows that 
\[
\Psi^*_{t}\eta =\eta, \quad \Psi^*_{t}\overline g = \overline g,
\]
and hence $V_0$ is a Killing vector field, that is,
\[
L_{V_0}\overline g = 0.
\]

\vskip12pt

The following lemma identifies the totally geodesic Legendrian submanifolds; it is used at
the end of the proofs in Section \ref{sec-rigidity}. Note that $\overline g$ is not the
Euclidean metric, so the conclusion is not immediate.

\begin{lem}\label{lem-tg}
Let $\Sigma^n\subset\mathbb R^{2n+1}$ be a connected complete Legendrian submanifold with
$B\equiv0$. Then, after an element of $\mathbb H^n\rtimes U(n)$, $\Sigma^n$ is the
Legendrian affine $n$-plane
\begin{equation}\label{eqn-affplane}\aligned
\Bigl\{\bigl(x,\ Ax+q,\ c+\tfrac12\,q\cdot x\bigr)\ :\ x\in\mathbb R^n\Bigr\},
\qquad A=A^{T},\ q\in\mathbb R^n,\ c\in\mathbb R .
\endaligned\end{equation}
Conversely every such plane is a complete totally geodesic Legendrian submanifold.
\end{lem}

\begin{proof}
Suppose first that $\Sigma^n$ is the Legendrian graph
$F(x)=\bigl(x,\,Du(x),\,u-\tfrac12x\cdot Du\bigr)$ of a smooth function $u$ on an open
subset of $\mathbb R^n$. Writing $e_i:=F_*\frac{\p}{\p x_i}$, a direct computation using
\eqref{eqn-LeM2} gives
\begin{equation}\label{eqn-graphframe}\aligned
e_i=\tfrac12E_i-\tfrac12\sum_k u_{ki}E_{n+k},
\endaligned\end{equation}
the $\xi$-components cancelling because $F$ is Legendrian. Hence, by
\eqref{eqn-covariant},
\begin{equation}\label{eqn-graphconn}\aligned
\overline\n_{e_i}e_j
= -\tfrac12\sum_l u_{ijl}\,E_{n+l}+\tfrac14\bigl(u_{ji}-u_{ij}\bigr)\xi
= -\tfrac12\sum_l u_{ijl}\,E_{n+l},
\endaligned\end{equation}
the two Reeb terms cancelling because $D^2u$ is symmetric.

We claim that
\begin{equation}\label{eqn-transverse}\aligned
T\Sigma^n\cap\mathrm{span}\{E_{n+1},\cdot\cdot\cdot,E_{2n}\}=\{0\} .
\endaligned\end{equation}
Indeed, since $E_1,\cdot\cdot\cdot,E_{2n}$ are linearly independent, a vector is
determined by its components along $E_1,\cdot\cdot\cdot,E_n$ and along
$E_{n+1},\cdot\cdot\cdot,E_{2n}$ separately. By \eqref{eqn-graphframe}, a general tangent
vector is
\begin{equation*}\aligned
W=\sum_\ell a_\ell\, e_\ell
=\tfrac12\sum_\ell a_\ell E_\ell
-\tfrac12\sum_k\Bigl(\sum_\ell a_\ell u_{k\ell}\Bigr)E_{n+k} ,
\endaligned\end{equation*}
whose component along $E_1,\cdot\cdot\cdot,E_n$ is $\tfrac12\sum_\ell a_\ell E_\ell$, with
coefficients that do not involve $u$. Hence, if $W$ lies in
$\mathrm{span}\{E_{n+1},\cdot\cdot\cdot,E_{2n}\}$, that component vanishes, which forces
$a_1=\cdot\cdot\cdot=a_n=0$ and therefore $W=0$. This proves \eqref{eqn-transverse}.

Now suppose $B\equiv0$. Then $\overline\n_{e_i}e_j$ has no normal component, so by
\eqref{eqn-graphconn} the vector $\sum_l u_{ijl}E_{n+l}$ is tangent to $\Sigma^n$; as it
also lies in $\mathrm{span}\{E_{n+1},\cdot\cdot\cdot,E_{2n}\}$, it vanishes by
\eqref{eqn-transverse}. Since the $E_{n+l}$ are linearly independent, $u_{ijl}\equiv0$, so
that $D^2u\equiv A$ is a constant symmetric matrix and
$u=\tfrac12x^{T}Ax+q\cdot x+c$. The
third coordinate then collapses,
\begin{equation*}\aligned
u-\tfrac12 x\cdot Du
=\tfrac12x^{T}Ax+q\cdot x+c-\tfrac12x\cdot(Ax+q)
=c+\tfrac12\,q\cdot x ,
\endaligned\end{equation*}
so that $F$ is affine in $x$ and its image is \eqref{eqn-affplane}. Conversely, for such a
plane $D^3u=0$, so $\overline\n_{e_i}e_j=0$ by \eqref{eqn-graphconn} and the plane is
totally geodesic; it is complete, being a closed affine subspace of $\mathbb R^{2n+1}$ on
which the induced metric is the flat metric $\tfrac14(I+A^2)$.

In general, fix $p\in\Sigma^n$. After a left translation of $\mathbb H^n$ we may assume
$p=0$, and after an element of $U(n)$ we may assume that $T_p\Sigma^n$ is transverse to
$\mathrm{span}\{E_{n+1},\cdot\cdot\cdot,E_{2n}\}$; then $\Sigma^n$ is a Legendrian graph near
$p$, and by the previous paragraph it agrees near $p$ with a plane $P$ of the form
\eqref{eqn-affplane}, with $T_pP=T_p\Sigma^n$. Both $\Sigma^n$ and $P$ are complete and
totally geodesic, so each is the image under $\exp_p$ of $T_p\Sigma^n$; by uniqueness of
ambient geodesics, $\Sigma^n=P$.
\end{proof}

\begin{rem}
For a Legendrian translating soliton, $B\equiv0$ forces $H\equiv0$, and
\eqref{eqn-LeSh} then reduces to $V_0^{N}=-2\theta\,\xi$. Thus the translating soliton
equation further constrains the direction of the plane \eqref{eqn-affplane} and the value
of the constant Legendrian angle $\theta$.
\end{rem}

\vskip24pt

\section{Geometric interpretation of $V_0$}\label{sec-motivation}

Two features of the definition \eqref{eqn-LeSh}--\eqref{eqn-LeSh1} may look ad hoc at first sight: the field $V_0$ is not a constant vector field, and the velocity appearing in the soliton equation is $H-2\theta\xi$ rather than $H$. Neither is a matter of choice. The first is dictated by the structure of the automorphism group of the contact Euclidean space (\S\ref{ssec-lagmodel}--\S\ref{ssec-generator}), the second by Smoczyk's Legendrian mean curvature flow (\S\ref{ssec-soliton}). 

\subsection{The Lagrangian model: constant vectors as a translation subgroup}\label{ssec-lagmodel}

In $\mathbb C^n$, a Lagrangian translating soliton is a Lagrangian immersion $F:L^n\to\mathbb C^n$ satisfying $H=V^{\perp}$ for a \emph{constant} vector $V$. What makes this definition natural is the splitting
\begin{equation}\label{eqn-mot-isom}
\mathrm{Aut}\big(\mathbb C^n, J, \la\cdot,\cdot\ra\big)=\mathbb R^{2n}\rtimes U(n)
\end{equation}
of the group of holomorphic isometries into a simply connected normal subgroup acting simply transitively by translations, together with the isotropy subgroup $U(n)$ at the origin. A constant vector is precisely an element of the Lie algebra of the translation subgroup $\mathbb R^{2n}$, and $\mathcal{T}_t(p)=p+tV$ is the one-parameter subgroup it generates. Since $\mathcal{T}_t$ is an isometry, it intertwines with the mean curvature operator, and since it is a symplectomorphism, it preserves the Lagrangian condition; hence $F(\cdot,t)=\mathcal{T}_t\circ F(\cdot,0)$ solves Lagrangian mean curvature flow if and only if $H=V^\perp$ at $t=0$.

The notion of a ``constant vector'' is therefore not metric but group-theoretic: it is a generator of the translation subgroup in \eqref{eqn-mot-isom}. It is this description, rather than the coordinate one, that survives in the contact setting.

\subsection{The contact Euclidean space: the translation subgroup is the Heisenberg group}\label{ssec-heisenberg}

Equip $\mathbb R^{2n+1}$ with the group law
\begin{equation}\label{eqn-mot-grouplaw}
(x,y,z)\cdot(x',y',z')=\Big(x+x',\ y+y',\ z+z'+\tfrac12(y\cdot x'-x\cdot y')\Big),
\end{equation}
which makes it the $(2n+1)$-dimensional Heisenberg group $\mathbb H^n$. Writing $L_{g_0}:p\mapsto g_0\cdot p$ for left translation, a direct computation from \eqref{eqn-LeM1} gives $L_{g_0}^*\eta=\eta$; since left translation also fixes $dx^i$ and $dy^i$, it preserves the horizontal part of $\overline g$ as well, so $L_{g_0}^*\overline g=\overline g$ for every $g_0\in\mathbb H^n$. Consequently
\begin{equation}\label{eqn-mot-aut}
\mathrm{Aut}(\mathbb R^{2n+1},\Phi,\xi,\eta,\overline g)=\mathbb H^n\rtimes U(n),
\end{equation}
in exact parallel with \eqref{eqn-mot-isom}, the only difference being that the abelian normal subgroup $\mathbb R^{2n}$ is replaced by the non-abelian group $\mathbb H^n$. Moreover $L_{g_0}$ preserves $\eta$ on the nose, not merely up to a conformal factor, and therefore carries Legendrian submanifolds to Legendrian submanifolds.

\subsection{\texorpdfstring{$V_0$ as the generator of a translation}{V0 as the generator of a translation}}\label{ssec-generator}

For $(a,b,c)\in\mathfrak h^n\cong\mathbb R^{2n+1}$, the curve $g_0(t)=(ta,tb,tc)$ is a one-parameter subgroup of \eqref{eqn-mot-grouplaw}, and left translation along it is precisely the flow $\Psi_t$ of Section \ref{sec-prelim}, namely
\[
\Psi_t=L_{g_0(t)},\qquad \Psi_t(x,y,z)=\big(x+ta,\ y+tb,\ z+tc+\tfrac t2(b\cdot x-a\cdot y)\big).
\]
Differentiating at $t=0$ returns exactly $V_0$ of \eqref{eqn-LeSh1}. Thus $V_0$ is a generator of the translation subgroup $\mathbb H^n$ in \eqref{eqn-mot-aut}, the exact counterpart of a constant vector in \eqref{eqn-mot-isom}.

Because $\mathbb H^n$ is not abelian, such a generator is no longer a coordinate-constant vector field. Generators of left translations are \emph{right-invariant} vector fields, and the right-invariant field determined by $(a,b,c)$ is \eqref{eqn-LeSh1}, whereas the left-invariant one is
\[
\sum_i a_i\frac{\p}{\p x_i}+\sum_i b_i\frac{\p}{\p y_i}+\Big(c+\tfrac12{\textstyle\big(\sum_i a_iy_i-\sum_i b_ix_i\big)}\Big)\frac{\p}{\p z},
\]
which differs from $V_0$ by the sign of the twisted vertical term. Neither of the two agrees with the coordinate-constant field $\sum_i a_i\p_{x_i}+\sum_i b_i\p_{y_i}+c\,\p_z$, and of the three only $V_0$ is Killing. Indeed $\overline g$ is left-invariant, so left translations are isometries and $L_{V_0}\overline g=0$; right translations are not, and a direct computation gives
\[
L_W\eta=\tfrac12{\textstyle\sum_i}\big(a_i\,dy^i-b_i\,dx^i\big),\qquad
L_{W'}\eta=\tfrac14{\textstyle\sum_i}\big(a_i\,dy^i-b_i\,dx^i\big)
\]
for the left-invariant field $W$ and the coordinate-constant field $W'$, so that neither preserves $\eta$, let alone $\overline g$, unless $a=b=0$. In this precise sense \eqref{eqn-LeSh1}, and not a coordinate-constant expression, is the correct analogue of a constant vector.

\begin{rem}\label{rem-cocycle}
The twisted vertical component of $V_0$ is the infinitesimal form of the central cocycle $\tfrac12(y\cdot x'-x\cdot y')$ in \eqref{eqn-mot-grouplaw}, and it is exactly what measures the non-commutativity of $\mathbb H^n$: dropping that cocycle leaves $\eta=\tfrac12dz$ with $d\eta=0$, so the contact structure degenerates, the group law becomes ordinary vector addition, and $V_0$ reduces to a genuine constant vector, recovering the Lagrangian picture.
\end{rem}

\subsection{\texorpdfstring{Equation \eqref{eqn-LeSh} as the analogue of $H=V^\perp$}{The soliton equation as the analogue of H = V-perp}}\label{ssec-soliton}

Unlike the Lagrangian case, where the ordinary mean curvature flow $\partial_tF=H$ preserves the Lagrangian condition, the class of Legendrian submanifolds is \emph{not} preserved by $\partial_tF=H$. Smoczyk \cite{Smo03} showed that the flow which does preserve it is
\begin{equation}\label{eqn-mot-lmcf}
\partial_tF=H-2\theta\xi,
\end{equation}
now called Legendrian mean curvature flow. The coefficient here is not at our disposal. A normal variation $W=f\xi+\Phi P$, with $f\in C^\infty(\Sigma^n)$ and $P\in\Gamma(T\Sigma^n)$, preserves the Legendrian condition to first order precisely when
\[
\n f=c_0\,P,\qquad\text{where}\quad d\eta(Y,Z)=c_0\,\overline g(\Phi Y,Z)\ \ \text{for}\ Y,Z\in\ker\eta,
\]
and for the normalization \eqref{eqn-LeM1} one computes $c_0=-2$. Since $H=\Phi\n\theta$ by \eqref{eqn-LeSh3} has vanishing $\xi$-component, $H$ alone violates this criterion whenever $\theta$ is non-constant; among the corrections $H-\lambda\theta\xi$, which replace $f$ by $-\lambda\theta$ while leaving $P=\n\theta$ unchanged, the criterion reads $-\lambda=c_0$ and singles out $\lambda=2$.

Granting \eqref{eqn-mot-lmcf}, the definition \eqref{eqn-LeSh} is nothing but its self-similarity equation under the ambient isometry $\Psi_t$: since $\Psi_t$ preserves $\eta$ strictly and intertwines with the mean curvature operator,
\[
F(\cdot,t)=\Psi_t\circ F(\cdot,0)\ \ \text{solves}\ \eqref{eqn-mot-lmcf}\ \text{up to reparametrisation}\quad\Longleftrightarrow\quad H-2\theta\xi=V_0^N\ \text{at }t=0.
\]
This is the Legendrian counterpart of $H=V^\perp$, with $H$ replaced by the velocity of the flow that actually preserves the Legendrian class.

\begin{rem}
The same coefficient accounts for the cancellation in Lemma \ref{lem-1}. Both the term $-2|H|^2$ recorded there and the identity $|\n H|^2=|H|^2+|\n^2\theta|^2$ of \eqref{eqn-LeTSG6} come from a single source, the $\xi$-component $\la e_i,\n\theta\ra\xi$ of $\n_{e_i}H$; they cancel against each other, so that Lemma \ref{lem-1} may equally be stated as
\[
\mathcal{L}_{II}|H|^2=2|\n^2\theta|^2-2|A^H|^2.
\]
This $\xi$-component is computed twice in Section \ref{sec-weitz}: from the Legendrian condition alone, $\la\n_{e_i}H,\xi\ra=e_i(\theta)$ by \eqref{eqn-LeSh3}, as in the proof of Corollary \ref{cor-1}; and from the soliton equation, as the coefficient $\la H,\Phi e_i\ra=e_i(\theta)$ of $\xi$ in \eqref{eqn-LeT6}. Had the velocity in \eqref{eqn-mot-lmcf} been $H-\lambda\theta\xi$, the second computation, with $2$ replaced by $\lambda$ in \eqref{eqn-LeT3} and \eqref{eqn-LeT5}, would have given
\[
\n_{e_i}H=-\la V_0,e_k\ra B_{ik}+(\lambda-1)\,e_i(\theta)\,\xi ,
\]
and since $\la B_{ik},\xi\ra=0$ by \eqref{eqn-Bxi}, comparison with the first computation yields $(\lambda-2)\,e_i(\theta)=0$. For $\lambda\neq2$ the equation $H-\lambda\theta\xi=V_0^N$ therefore forces $\theta$ to be constant and $H=\Phi\n\theta=0$: it admits only minimal solutions, and the question of a residual term in Lemma \ref{lem-1} does not arise. The coefficient $2$ forced by the Legendrian invariance of \eqref{eqn-mot-lmcf} is thus also the only one for which the soliton equation has non-minimal solutions, and the cancellation in Lemma \ref{lem-1} is a consequence of that coefficient rather than a separate calibration.
\end{rem}

\subsection{\texorpdfstring{The contact Hamiltonian associated to $V_0$}{The contact Hamiltonian associated to V0}}\label{ssec-hamiltonian}

In the Lagrangian model the constant vector $V$ corresponds to the linear function $\la V,\cdot\ra$, from which the scalar translating soliton equation is obtained. Its counterpart here is the \emph{contact Hamiltonian}
\begin{equation}\label{eqn-mot-hV}
h_{V_0}:=\eta(V_0)=\tfrac12\big(c+b\cdot x-a\cdot y\big),
\end{equation}
which is exactly the $\xi$-component of $V_0$ computed in \eqref{eqn-LeT1} below. Its non-constant part is homogeneous of degree $1$ under the anisotropic Heisenberg dilations $(x,y,z)\mapsto(\lambda x,\lambda y,\lambda^2z)$, so that $h_{V_0}$ plays the role in $\mathfrak h^n$ that the function $-\la JV,x\ra$, whose Hamiltonian vector field is the constant field $V$, plays in $\mathbb R^{2n}$. More generally, any strict contact Killing field $V$, that is $L_V\eta=L_V\overline g=0$, is recovered from $h_V=\eta(V)$ by
\[
V=h_V\,\xi+\frac{1}{c_0}\,\Phi\big(\n^{\mathcal D}h_V\big)=h_V\,\xi-\frac12\,\Phi\big(\n^{\mathcal D}h_V\big),
\]
where $\mathcal D=\ker\eta$ and $\n^{\mathcal D}$ is the horizontal gradient (cf. \cite{Bla02}); this is the contact analogue of the Hamiltonian vector field formula $V=J\n h$ in K\"ahler geometry, and it is through this correspondence that \eqref{eqn-LeSh} reduces to a scalar equation in the graphical case.

\subsection{\texorpdfstring{$\mathcal D$-homothety and the anisotropic dilation}{D-homothety and the anisotropic dilation}}\label{ssec-dhom}

For $\kappa>0$ the $\mathcal D$-homothetic deformation \eqref{eqn-int-dhom} of Tanno
\cite{Tan68} is again a Sasakian structure
\begin{equation*}
\eta_\kappa=\kappa\eta,\qquad \xi_\kappa=\kappa^{-1}\xi,\qquad \Phi_\kappa=\Phi,\qquad
\overline g_\kappa=\kappa\,\overline g+(\kappa^{2}-\kappa)\,\eta\otimes\eta ,
\end{equation*}
with the same contact distribution $\mathcal D$; it preserves the $\eta$-Einstein condition
\cite{BGM06} and changes the $\Phi$-sectional curvature of a Sasakian space form from $c$ to
$(c+3)/\kappa-3$ (cf. \cite{Bla02}). The following lemma records its effect on Legendrian
submanifolds and on \eqref{eqn-mot-lmcf}. It is elementary, but it is what makes the choice
of the flat model, and of the dilation $\delta_\lambda$, the right ones.

\begin{lem}\label{lem-Dhom}
Let $\Sigma^n$ be a Legendrian submanifold of a Sasakian manifold
$(M,\eta,\xi,\Phi,\overline g)$ and let $\kappa>0$. Then, with respect to
$\overline g_\kappa$:
\begin{itemize}
\item[(i)] $\overline\n^{\kappa}_{U}W=\overline\n_{U}W$ for all $U,W\in\Gamma(\mathcal D)$;
the normal bundle $\mathbb R\xi\oplus\Phi(T\Sigma^n)$, the second fundamental form $B$ and
the Legendrian angle $\theta$ are unchanged, while the induced metric is $\kappa g$ and
$H_\kappa=\kappa^{-1}H$;
\item[(ii)] $H_\kappa-2\theta\,\xi_\kappa=\kappa^{-1}\bigl(H-2\theta\,\xi\bigr)$; hence
$F(\cdot,t)$ solves \eqref{eqn-mot-lmcf} for $\overline g$ if and only if $F(\cdot,t/\kappa)$
solves it for $\overline g_\kappa$;
\item[(iii)] $|H_\kappa|^{2}=\kappa^{-1}|H|^{2}$ and $|B_\kappa|^{2}=\kappa^{-1}|B|^{2}$, the
norms being those of $\overline g_\kappa$ and $\kappa g$; in particular the hypotheses
$\cos\theta\geq\d$ and $|H|^{2}\geq\e|B|^{2}$ are unchanged by $\mathcal D$-homothety.
\end{itemize}
If moreover $M=\mathbb R^{2n+1}$ is the contact Euclidean space and
$\delta_\lambda(x,y,z)=(\lambda x,\lambda y,\lambda^{2}z)$ with $\lambda>0$, then
\begin{itemize}
\item[(iv)] $\delta_\lambda^{*}\eta=\lambda^{2}\eta$ and
$\delta_\lambda^{*}\overline g=\overline g_{\lambda^{2}}$, so that $\delta_\lambda$ is an
isomorphism of Sasakian structures from $\overline g_{\lambda^{2}}$ to $\overline g$;
consequently $\delta_\lambda\circ F(\cdot,\lambda^{-2}t)$ solves \eqref{eqn-mot-lmcf}
whenever $F$ does;
\item[(v)] $\delta_\lambda$ carries the Legendrian translating soliton \eqref{eqn-LeSh}
determined by $(a_i,b_i,c)$ to the one determined by
$(\lambda^{-1}a_i,\ \lambda^{-1}b_i,\ c)$.
\end{itemize}
\end{lem}

\begin{proof}
(i) Let $U,W,Y\in\Gamma(\mathcal D)$. Since $\overline g_\kappa=\kappa\overline g$ on
$\mathcal D$ and $\overline g_\kappa(\xi,Y)=0$, every one of the six terms of the Koszul
formula for $\overline g_\kappa(\overline\n^{\kappa}_UW,Y)$ equals $\kappa$ times the
corresponding term for $\overline g$, whence
$\overline g_\kappa(\overline\n^{\kappa}_UW,Y)=\kappa\,\overline g(\overline\n_UW,Y)$ and
the $\mathcal D$-components of $\overline\n^{\kappa}_UW$ and $\overline\n_UW$ agree. Both
structures being Sasakian with the same $\Phi$, we have $\overline\n^{\kappa}_U\xi_\kappa
=-\Phi U=\overline\n_U\xi$, and since $\overline g_\kappa(\xi_\kappa,\xi_\kappa)=1$,
\begin{equation*}
\overline g_\kappa\bigl(\overline\n^{\kappa}_UW,\xi_\kappa\bigr)
=-\overline g_\kappa\bigl(W,\overline\n^{\kappa}_U\xi_\kappa\bigr)
=\kappa\,\overline g(W,\Phi U)
=\kappa\,\overline g\bigl(\overline\n_UW,\xi\bigr);
\end{equation*}
multiplying by $\xi_\kappa=\kappa^{-1}\xi$ shows that the vertical components agree too, so
$\overline\n^{\kappa}_UW=\overline\n_UW$.

Since $\Sigma^n$ is Legendrian, $T\Sigma^n\subset\mathcal D$ and the splitting
$TM=T\Sigma^n\oplus\mathbb R\xi\oplus\Phi(T\Sigma^n)$ is orthogonal for $\overline g$ and for
$\overline g_\kappa$ alike; hence the normal projections coincide and $B_\kappa=B$ as a
vector valued form. The induced metric is $\kappa g$, so
$H_\kappa=\mathrm{trace}_{\kappa g}B=\kappa^{-1}H$. Finally, an orthonormal tangent frame
for $\kappa g$ is $\kappa^{-1/2}$ times one for $g$, so the complex determinant in
\eqref{eqn-angledet} is multiplied by the positive number $\kappa^{-n/2}$ and its argument
$\theta$ is unchanged.

(ii) Immediate from (i), since $\xi_\kappa=\kappa^{-1}\xi$.

(iii) By \eqref{eqn-Bxi} the form $B$ takes its values in $\Phi(T\Sigma^n)\subset\mathcal D$,
on which $\overline g_\kappa=\kappa\overline g$; hence
$|B_\kappa|^{2}=(\kappa g)^{ik}(\kappa g)^{jl}\,\overline g_\kappa(B_{ij},B_{kl})
=\kappa^{-1}|B|^{2}$ and $|H_\kappa|^{2}=\kappa\,|\kappa^{-1}H|^{2}=\kappa^{-1}|H|^{2}$.

(iv) Both identities are a direct computation from \eqref{eqn-LeM1}. The first part of the
assertion follows, and the second from (ii) applied with $\kappa=\lambda^{2}$.

(v) Conjugating the flow $\Psi_t$ of Section \ref{ssec-generator} by $\delta_\lambda$ gives
$\delta_\lambda\circ\Psi^{(a,b,c)}_{t}\circ\delta_\lambda^{-1}=\Psi^{(a,b,\lambda c)}_{\lambda t}$,
so that $(\delta_\lambda)_{*}V_0^{(a,b,c)}=\lambda\,V_0^{(a,b,\lambda c)}$. If $\Sigma^n$
satisfies \eqref{eqn-LeSh} for $\overline g$, then by (ii) it satisfies
$H-2\theta\xi=\lambda^{-2}V_0^{(a,b,c)N}$ for $\overline g_{\lambda^{2}}$; pushing forward by
the isomorphism $\delta_\lambda$ of (iv), which commutes with the normal projection, the
image $\delta_\lambda(\Sigma^n)$ satisfies \eqref{eqn-LeSh} for $\overline g$ with
$\lambda^{-2}\cdot\lambda\,V_0^{(a,b,\lambda c)}=V_0^{(\lambda^{-1}a,\,\lambda^{-1}b,\,c)}$,
$V_0$ being linear in its parameters.
\end{proof}

\begin{rem}
Part (v) says that the parameter $\alpha$ of the family \eqref{eqn-grim} is inessential:
$\delta_\lambda$ carries the Legendrian grim reaper cylinder with parameter $\alpha$ to the
one with parameter $\alpha/\lambda$, and the whole family is a single orbit of
$\{\delta_\lambda\}_{\lambda>0}$. This is consistent with \eqref{eqn-grimdata}, since by
(iii) the identity $|H|^{2}=|B|^{2}$ and the equality $\inf\cos\theta=0$ are both
$\delta_\lambda$-invariant.
\end{rem}

\vskip24pt


\section{A Weitzenb\"ock formula for the mean curvature}\label{sec-weitz}

\vskip12pt

In this section, we shall give a Weitzenb\"ock formula for the mean curvature of the Legendrian translating soliton as follows.

\vskip8pt

Let $\mathcal{L}_{II}(\cdot):= \Delta + \la V_0^{T}, \n{\cdot}  \ra$ be the drift-Laplacian operator on $\Sigma^n$.

\begin{lem}\label{lem-1}

Let $\Sigma^n$ be a Legendrian translating soliton in the contact Euclidean space $\mathbb R^{2n+1}$, then the mean curvature satisfies
 \begin{equation}\label{eqn-LeTM1}\aligned
\mathcal{L}_{II}|H|^2 =& 2|\n H|^2 - 2|H|^2 - 2 |A^H|^2.
\endaligned
\end{equation}

\end{lem}

\begin{proof}

An easy calculation gives 
\begin{equation}\label{eqn-LeT1}\aligned
V_0=& a_i \frac{\p}{\p x_i} + b_i \frac{\p}{\p y_i} + \Big(c+\frac{1}{2}\big( b_i x_i - a_i y_i\big)\Big) \frac{\p}{\p z} \\
=& a_i \left(  \frac{1}{2}E_i - \frac{1}{4}y_i \xi \right) + b_i \left(  -\frac{1}{2}E_{n+i} + \frac{1}{4}x_i\xi \right) +\Big[ c+ \frac{1}{2}(b_ix_i-a_iy_i)\Big]\cdot \frac{1}{2}\xi \\
=& \frac{1}{2}a_i E_i - \frac{1}{2}b_i E_{n+i} + \frac{1}{2}\left( c+ b_i x_i - a_i y_i \right) \xi.
\endaligned
\end{equation}
For any 
\[
Y := r_i E_i +s_i E_{n+i} +p\xi \in \Gamma(\mathbb R^{2n+1}),
\]
we have
\begin{equation}\label{eqn-LegT1}\aligned
\overline{\n}_{Y}V_0=& \overline{\n}_Y \Big[ \frac{1}{2}a_i E_i - \frac{1}{2}b_i E_{n+i} + \frac{1}{2}\left( c+ b_i x_i - a_i y_i \right) \xi \Big] \\
=& \frac{1}{2}a_i \overline\n_{Y}E_i -\frac{1}{2}b_i \overline\n_{Y} E_{n+i} + \frac{1}{2} \Big( \overline\n_{Y}(c+b_ix_i-a_iy_i)\Big) \xi \\
& + \frac{1}{2}(c+b_ix_i-a_iy_i) \overline\n_{Y} \xi.
\endaligned
\end{equation}
Direct computation gives us
\begin{equation}\label{eqn-LegT2}\aligned
\overline{\n}_{Y}E_i =& r_j \overline{\n}_{E_j}E_i + s_j \overline{\n}_{E_{n+j}} E_i + p \overline{\n}_{\xi}E_i = -p E_{n+i} -s_i \xi, \\
\overline{\n}_{Y}E_{n+i} =& r_j \overline{\n}_{E_j}E_{n+i} + s_j \overline{\n}_{E_{n+j}} E_{n+i} + p \overline{\n}_{\xi}E_{n+i} = p E_i + r_i \xi.
\endaligned
\end{equation}
Notice that
\[
p= \la Y, \xi \ra = \eta(Y),
\]
and
\begin{equation*}\aligned
Y=& r_j E_j + s_j E_{n+j}+p \xi \\
=& r_j \Big( 2\frac{\p}{\p x_j} + y_j \frac{\p}{\p z} \Big) + s_j \Big( -2\frac{\p}{\p y_j} + x_j \frac{\p}{\p z} \Big) +2p \frac{\p}{\p z} \\
=& 2r_j \frac{\p}{\p x_j} - 2s_j \frac{\p}{\p y_j} + (x_j y_j +x_j s_j +2p)\frac{\p}{\p z}.
\endaligned
\end{equation*} 
Then we get
\begin{equation}\label{eqn-LegT3}\aligned
\overline\n_{Y}(c+b_ix_i-a_iy_i) = 2b_i r_i + 2a_i s_i.
\endaligned
\end{equation}
Plugging \eqref{eqn-LegT2} and \eqref{eqn-LegT3} into \eqref{eqn-LegT1}, 
\begin{equation}\label{eqn-LegT4}\aligned
\overline\n_{Y} V_0 =& \frac{1}{2} a_i (-p E_{n+i} -s_i \xi) -  \frac{1}{2} b_i (p E_i + r_i \xi) \\
& + \frac{1}{2}(2b_i r_i + 2a_i s_i) \xi - \frac{1}{2}(c+b_ix_i-a_iy_i)\Phi Y \\
=& -\frac{1}{2} a_i p E_{n+i} - \frac{1}{2} b_i p E_i + \frac{1}{2}(a_i s_i + b_i r_i) \xi - \la V_0, \xi \ra \Phi Y.
\endaligned
\end{equation}
Since 
\begin{equation}\label{eqn-LegT5}\aligned
\la V_0, \Phi Y \ra =& \la  \frac{1}{2}a_i E_i - \frac{1}{2}b_i E_{n+i} + \frac{1}{2}\left( c+ b_i x_i - a_i y_i \right) \xi,   r_i E_{n+i} -s_i E_i \ra \\
=& -\frac{1}{2}(a_i s_i + b_i r_i), \\
\Phi V_0 =& \frac{1}{2}a_i E_{n+i} + \frac{1}{2}b_i E_i,
\endaligned
\end{equation}
thus from \eqref{eqn-LegT4} and \eqref{eqn-LegT5}, we obtain
\begin{equation}\label{eqn-LegT6}\aligned
\overline\n_{Y} V_0 =& -\la Y, \xi \ra \Phi V_0 - \la V_0, \Phi Y \ra \xi - \la V_0, \xi \ra \Phi Y.
\endaligned
\end{equation}
For fixed $x_0 \in \Sigma^n$, let $\{ e_i \}$ be an orthonormal frame field on $\Sigma^n$ such that $\left.\n_{e_i}e_j \right|_{x_0}=0$.  Then by \eqref{eqn-LegT6} and the Legendrian translating soliton equation, we derive
\begin{equation}\label{eqn-LegT7}\aligned
\overline\n_{e_i} V_0 =& -\la e_i, \xi \ra \Phi V_0 - \la V_0, \Phi e_i \ra \xi - \la V_0, \xi \ra \Phi e_i \\
=& 0- \la H-2\theta \xi, \Phi e_i \ra \xi - \la V_0, \xi \ra \Phi e_i \\
=& - \la H, \Phi e_i \ra \xi -  \la V_0, \xi \ra \Phi e_i. 
\endaligned
\end{equation}
By the Legendrian translating soliton equation, we get
 \begin{equation}\label{eqn-LeT3}\aligned
\n_{e_j} H =& \left(\overline{\n}_{e_j}H \right)^N= \left( \overline{\n}_{e_j} \left( V_0 - \la V_0, e_k \ra e_k + 2\theta \xi \right) \right)^N \\
=& \left( \overline{\n}_{e_j}  V_0 \right)^N -  \left( \overline{\n}_{e_j}  \left(\la V_0, e_k \ra e_k\right) \right)^N +  2\left( \overline{\n}_{e_j}  (\theta \xi) \right)^N.
\endaligned
\end{equation}
Direct computation gives
 \begin{equation}\label{eqn-LeT4}\aligned
\left( \overline{\n}_{e_j}  \left(\la V_0, e_k \ra e_k\right) \right)^N = \la V_0, e_k \ra (\overline{\n}_{e_j}e_k)^N = \la V_0, e_k \ra B_{jk},
\endaligned
\end{equation}
and 
 \begin{equation}\label{eqn-LeT5}\aligned
2\left( \overline{\n}_{e_j}  \left( \theta \xi \right) \right)^N =2 \la \n \theta, e_j \ra \xi + 2\theta (-\Phi e_j) =2 \la H, \Phi e_j \ra \xi + \la V_0, \xi \ra \Phi e_j.
\endaligned
\end{equation}
Substituting (\ref{eqn-LegT7}), (\ref{eqn-LeT4}) and (\ref{eqn-LeT5}) into (\ref{eqn-LeT3}), we have
 \begin{equation}\label{eqn-LeT6}\aligned
\n_{e_j} H = - \la V_0, e_k \ra B_{jk} + \la H, \Phi e_j \ra \xi. 
\endaligned
\end{equation}
The above equality (\ref{eqn-LeT6}) implies
 \begin{equation}\label{eqn-LeT7}\aligned
\n_{e_i}\n_{e_j} H =& \left( \overline{\n}_{e_i} \n_{e_j}H \right)^N =  \left( \overline{\n}_{e_i} \left(- \la V_0, e_k \ra B_{jk} + \la H, \Phi e_j \ra \xi \right) \right)^N. 
\endaligned
\end{equation}
By \eqref{eqn-LegT7}, we get
 \begin{equation}\label{eqn-LeT8}\aligned
& \overline{\n}_{e_i} \left(- \la V_0, e_k \ra B_{jk} \right) \\
 =& - \la \overline\n_{e_i}V_0, e_k \ra B_{jk} -  \la V_0, \overline{\n}_{e_i}e_k \ra B_{jk} - \la V_0, e_k \ra \overline{\n}_{e_i}B_{jk} \\
 =& -\la V_0, B_{ik} \ra B_{jk} - \la V_0, e_k \ra \overline{\n}_{e_i}B_{jk}.
\endaligned
\end{equation}
From (\ref{eqn-LeT6}), we obtain
 \begin{equation}\label{eqn-LeT9}\aligned
 \overline{\n}_{e_i} \la H, \Phi e_j \ra =& \la - \la V_0, e_k \ra B_{ik} + \la H, \Phi e_i \ra \xi, \Phi e_j \ra \\
 &+ \la H, \la e_i, e_j \ra \xi +\Phi \overline{\n}_{e_i}e_j \ra \\
 =& - \la V_0, e_k \ra \la B_{ik}, \Phi e_j \ra + \la H, \Phi  \overline{\n}_{e_i}e_j \ra \\
 =&  - \la V_0, e_k \ra \la B_{ik}, \Phi e_j \ra.
\endaligned
\end{equation}
Thus 
 \begin{equation}\label{eqn-LeT10}\aligned
 \overline{\n}_{e_i} \left( \la H, \Phi e_j \ra \xi \right)  =& - \la V_0, e_k \ra \la B_{ik}, \Phi e_j \ra \xi  -\la H, \Phi e_j \ra \Phi e_i.
\endaligned
\end{equation}
Combining (\ref{eqn-LeT7}), (\ref{eqn-LeT8}) with (\ref{eqn-LeT10}), it follows
 \begin{equation}\label{eqn-LeT11}\aligned
\n_{e_i}\n_{e_j} H =& - \la V_0, B_{ik} \ra B_{jk} - \la V_0, e_k \ra \n_{e_i}B_{jk} \\
&  -  \la V_0, e_k \ra \la B_{ik}, \Phi e_j \ra \xi - \la H, \Phi e_j \ra \Phi e_i.
\endaligned
\end{equation}
By direct computation, we have
 \begin{equation}\label{eqn-LeT12}\aligned
\D |H|^2 = &  e_ie_i |H|^2  
=  2e_i\la \n_{e_i}H, H \ra  
= 2\la \n_{e_i}\n_{e_i}H, H \ra + 2|\n H|^2.
\endaligned
\end{equation}
Then from (\ref{eqn-LeT11}) and  (\ref{eqn-LeT12}), we derive
 \begin{equation}\label{eqn-LeT13}\aligned
\D |H|^2 =& - 2 \la H, \Phi e_i \ra^2 - 2 \la V_0, B_{ik} \ra \la B_{ik}, H \ra \\
& - 2 \la V_0, e_k \ra \la \n_{e_i}B_{ik}, H \ra + 2|\n H|^2.
\endaligned
\end{equation}
Notice that
\begin{equation}\label{eqn-LegT8}\aligned
\la V_0, B_{ik} \ra = \la V_0^{N}, B_{ik} \ra = \la H-2\theta \xi, B_{ik} \ra = \la H, B_{ik} \ra.
\endaligned
\end{equation}
Direct calculation gives
 \begin{equation}\label{eqn-LeT26}\aligned
\overline{R}(e_i, e_l)e_j =& - ( \la e_i, \xi \ra \la e_j, \xi \ra e_l - \la e_l, \xi \ra \la e_j, \xi \ra e_i + \la e_i, e_j \ra \la e_l, \xi \ra \xi \\
& - \la e_l, e_j \ra \la e_i, \xi \ra \xi +\la \Phi e_l, e_j \ra \Phi e_i  - \la \Phi e_i, e_j \ra \Phi e_l + 2 \la e_i, \Phi e_l \ra \Phi e_j ) =0.
\endaligned
\end{equation}
Then by the Codazzi equation,
 \begin{equation*}\label{eqn-LeT27}\aligned
(\n_{e_i}B)_{lj} = (\n_{e_l}B)_{ij} + (\overline{R}(e_i, e_l)e_j)^N = (\n_{e_l}B)_{ij}.
\endaligned
\end{equation*}
This implies that
\begin{equation}\label{eqn-LegT9}\aligned
&- 2 \la V_0, e_k \ra \la \n_{e_i}B_{ik}, H \ra = -2 \la V_0, e_k \ra \la \n_{e_k}B_{ii}, H \ra \\
=& -2 \la V_0, e_k \ra \la \n_{e_k} H, H \ra 
= -2 \la \n_{V_0^{T}} H, H \ra 
= - \la V_0^{T}, \n |H|^2 \ra.
\endaligned
\end{equation}
Substituting \eqref{eqn-LegT8} and \eqref{eqn-LegT9} into \eqref{eqn-LeT13}, 
 \begin{equation*}\label{eqn-LegT10}\aligned
\D |H|^2 =& - 2|H|^2 - 2 \la H, B_{ik} \ra^2 
 - \la V_0^{T}, \n |H|^2 \ra + 2|\n H|^2.
\endaligned
\end{equation*}
Namely,
 \begin{equation*}\label{eqn-LegT11}\aligned
\mathcal{L}_{II} |H|^2 =&  2|\n H|^2 - 2|H|^2 - 2 \la H, B_{ik} \ra^2 \\
=& 2|\n H|^2 - 2|H|^2 - 2 |A^H|^2.
\endaligned
\end{equation*}
\end{proof}

\begin{cor}\label{cor-1}

Let $\Sigma^n$ be a Legendrian translating soliton in the contact Euclidean space $\mathbb R^{2n+1}$, then the mean curvature satisfies
 \begin{equation}\label{eqn-LeTM}\aligned
\mathcal{L}_{II}|H|^2 \geq &  2|\n |H||^2  -2 |B|^2 |H|^2.
\endaligned
\end{equation}

\end{cor}

\begin{proof}
From \eqref{eqn-LeTM1}, we get
 \begin{equation}\label{eqn-LeT43}\aligned
\mathcal{L}_{II}|H|^2
\geq   2|\n H|^2 - 2|H|^2  -2 |B|^2 |H|^2.
\endaligned
\end{equation}
By \eqref{eqn-LeSh3}, we have
 \begin{equation*}\label{eqn-LeTSG5}\aligned
\n_{e_i} H =& (\overline{\n}_{e_i} H)^N = (\overline{\n}_{e_i} (\Phi \n\theta))^N \\
=& \Big( (\overline{\n}_{e_i}\Phi)\n \theta +\Phi(\overline{\n}_{e_i}\n \theta)\Big)^N \\
=& \Big( \la e_i, \n \theta \ra\xi - \la \n \theta, \xi \ra e_i +\Phi(\overline{\n}_{e_i}\n \theta)\Big)^N \\
=&  \la e_i, \n \theta \ra\xi  + \Phi(\n_{e_i}\n \theta).
\endaligned
\end{equation*}
It follows that
 \begin{equation}\label{eqn-LeTSG6}\aligned
|\n H|^2 = & g^{ij}\la \n_{e_i}H, \n_{e_j}H \ra \\
=& g^{ij}\la e_i, \n\theta \ra \la e_j, \n\theta \ra + g^{ij}\la \n_{e_i}\n\theta, \n_{e_j}\n\theta \ra \\
=& |\n\theta|^2 +|\n^2\theta|^2 \\
=& |H|^2 +|\n^2\theta|^2.
\endaligned
\end{equation}
The Kato inequality implies that
 \begin{equation}\label{eqn-LegT12}\aligned
|\n |H||^2 = |\n |\n\theta||^2 \leq |\n^2\theta|^2.
\endaligned
\end{equation}
By \eqref{eqn-LeT43}--\eqref{eqn-LegT12}, we have
 \begin{equation*}\aligned
\mathcal{L}_{II}|H|^2 \geq &  2|\n |H||^2  -2 |B|^2 |H|^2.
\endaligned
\end{equation*}
\end{proof}

\section{Rigidity results of Legendrian translators}\label{sec-rigidity}

Since the hypothesis $|H|^2\geq\e|B|^2$ is preserved when $\e$ is decreased, while
$\e>1-\d$ continues to hold, we may and do assume throughout that $\e\leq1$.

\begin{lem}\label{lem-2}

Let $\Sigma^n$ be a Legendrian translating soliton in the contact Euclidean space $\mathbb R^{2n+1}$ with $\cos\theta \geq \d >0$ and $|H|^2\geq \e |B|^2$ with $\e> 1-\d$. Let $h := (\cos\theta)^{-1}$ and 
\[
\varphi =\varphi(h):= \frac{h^2}{(1-kh)^2},
\]
where $k:=\frac{1}{2}(1-\a_0+\d)$ and $\a_0$ is a constant belonging to $(1-\d, \min\{\e,1\})$;
such an $\a_0$ exists because $\d>0$, and $k>0$ since $\a_0<1$. Then we have
\begin{equation}\label{eqn-lag2}\aligned
\mathcal{L}_{II}(|H|^2\varphi) \geq &  \frac{(\a_0-1+\d)^2}{2\a_0} \varphi^2 |H|^4 
+ \frac{2}{ h(1-k h)} \la \n  h, \n(|H|^2\varphi)\ra.
\endaligned
\end{equation}

\end{lem}

\begin{proof}
From \eqref{eqn-LeSh3}, we get
\[
e_j(\theta) = \la e_j, \n\theta \ra =\la H, \Phi e_j \ra.
\]
It follows that 
\begin{equation}\label{eqn-LeTSG7}\aligned
e_ie_j(\theta) =& e_i \la H, \Phi e_j \ra = e_i \la 2\theta \xi + V_0^{N}, \Phi e_j \ra \\
=& e_i \la V_0, \Phi e_j \ra = \la \overline{\n}_{e_i}V_0 , \Phi e_j\ra + \la V_0, \overline{\n}_{e_i}(\Phi e_j) \ra.
 \endaligned
\end{equation}
By \eqref{eqn-LegT7} and \eqref{eqn-LeTSG7}, we obtain
\begin{equation}\label{eqn-LeTSG8}\aligned
e_ie_j(\theta) =& \la -\la H, \Phi e_i\ra \xi -\la V_0, \xi \ra \Phi e_i, \Phi e_j \ra + \la V_0, \la e_i, e_j \ra \xi + \Phi \overline{\n}_{e_i}e_j \ra \\
=& -\la V_0, \xi \ra \la e_i, e_j \ra + \la e_i, e_j \ra \la V_0, \xi \ra + \la V_0, \Phi\overline{\n}_{e_i}e_j \ra \\
=& \la V_0, \Phi\overline{\n}_{e_i}e_j \ra.
 \endaligned
\end{equation}
Notice that
\begin{equation}\label{eqn-LeTSG9}\aligned
(\n_{e_i}e_j)\theta =& \la \n\theta, \n_{e_i}e_j \ra = \la \Phi\n\theta, \Phi\n_{e_i}e_j \ra \\
=& \la H, \Phi\n_{e_i}e_j \ra = \la 2\theta\xi +V_0^{N}, \Phi\n_{e_i}e_j \ra \\
=& \la V_0^{N}, \Phi\n_{e_i}e_j \ra =  \la V_0, \Phi\n_{e_i}e_j \ra. 
 \endaligned
\end{equation}
Thus from \eqref{eqn-LeTSG8} and \eqref{eqn-LeTSG9} we derive
\begin{equation*}\aligned
\D\theta =& g^{ij} e_i e_j(\theta) - g^{ij}(\n_{e_i}e_j)\theta \\
=& g^{ij} \la V_0, \Phi\overline{\n}_{e_i}e_j \ra - g^{ij}\la V_0, \Phi \n_{e_i}e_j \ra \\
=& g^{ij} \la V_0, \Phi B_{ij} \ra = \la V_0, \Phi H \ra = - \la V_0^{T}, \n \theta \ra.
 \endaligned
\end{equation*}
Namely, we have
\begin{equation}\label{eqn-LeTSG10}\aligned
\mathcal{L}_{II}\theta = \D\theta + \la V_0^{T}, \n \theta \ra = 0.
 \endaligned
\end{equation}
By  (\ref{eqn-LeSh3}) and (\ref{eqn-LeTSG10}), we obtain
 \begin{equation}\label{eqn-ev2}\aligned
\mathcal{L}_{II} \cos\theta =& -\cos\theta|\n \theta|^2 -\sin\theta \mathcal{L}_{II} \theta \\
=& -\cos\theta |H|^2.
\endaligned
\end{equation}
Let 
\[
h=(\cos\theta)^{-1}.
\]
Then it follows
\begin{equation}\label{eqn-la3}\aligned
\mathcal{L}_{II} h = & - (\cos \theta)^{-2} \mathcal{L}_{II} \cos\theta + 2(\cos\theta)^{-3} |\n\cos \theta |^2 \\
=& (\cos \theta)^{-1} |H|^2 + 2\cos \theta |\n (\cos \theta)^{-1}|^2 \\
=& h |H|^2 + 2h^{-1}|\n h|^2.
\endaligned
\end{equation}
From the above equality (\ref{eqn-la3}) we get
 \begin{equation}\label{eqn-la6}\aligned
\mathcal{L}_{II} \varphi = & \varphi'' |\n h|^2 + \varphi' \mathcal{L}_{II}  h \\
= & \varphi'' |\n  h|^2 + \varphi'\left( h |H|^2 + 2h^{-1}|\n h|^2 \right).
\endaligned
\end{equation}
Then by  \eqref{eqn-LeTM} and the assumption on the mean curvature, we have
 \begin{equation}\label{eqn-la4-1}\aligned
\mathcal{L}_{II} |H|^2 \geq   2|\n |H||^2- \frac{2}{\e}|H|^4.
\endaligned
\end{equation}
From (\ref{eqn-la6}) and (\ref{eqn-la4-1}), we obtain
 \begin{equation}\label{eqn-lag7}\aligned
\mathcal{L}_{II} (|H|^2\varphi) = & \varphi \mathcal{L}_{II} |H|^2  + 2\la \n|H|^2, \n \varphi \ra + |H|^2 \mathcal{L}_{II}\varphi \\
\geq & \left( 2|\n |H||^2-\frac{2}{\e}|H|^4 \right)\varphi +2 \la \n |H|^2, \n \varphi \ra\\
&+|H|^2 \left[ \varphi'' |\n  h|^2 + \varphi'\left( h |H|^2 + 2h^{-1}|\n h|^2 \right) \right].
\endaligned
\end{equation}
Since 
\begin{equation}\label{eqn-lag55}\aligned
2\la \n|H|^2, \n \varphi \ra = &\varphi^{-1}\la \n(|H|^2\varphi), \n \varphi \ra - \varphi^{-1}|H|^2|\n \varphi|^2 + 2|H|\la \n|H|, \n \varphi \ra  \\
\geq &\varphi^{-1}\la \n(|H|^2\varphi), \n \varphi \ra - \varphi^{-1}|H|^2|\n \varphi|^2  \\
&-2|\n|H||^2\varphi -\frac{1}{2}|H|^2|\n\varphi|^2\varphi^{-1} \\
= &\varphi^{-1}\la \n(|H|^2\varphi), \n \varphi \ra -2|\n|H||^2\varphi -\frac{3}{2}|H|^2|\n\varphi|^2\varphi^{-1}.
\endaligned
\end{equation}
Therefore by (\ref{eqn-lag7}) and (\ref{eqn-lag55}), we have 
\begin{equation}\label{eqn-ev3}\aligned
\mathcal{L}_{II}(|H|^2 \varphi) \geq &  \left( \varphi'' +2\varphi'  h^{-1} - \frac{3}{2}\varphi'^2\varphi^{-1} \right)|H|^2|\n h|^2 \\
& + \left( \varphi'h - \frac{2}{\e}\varphi \right)|H|^4 + \varphi^{-1}\la \n(|H|^2\varphi), \n \varphi \ra.
\endaligned
\end{equation}

By direct computation, we have
\begin{equation*}\label{eqn-var1}\aligned
\varphi'= \frac{2h}{(1-k h)^3}, \quad \quad \varphi''=\frac{2(1+2kh)}{(1-k h)^4},
\endaligned
\end{equation*}
\begin{equation}\label{eqn-var111}\aligned
&\varphi'' +2\varphi'  h^{-1} - \frac{3}{2}\varphi'^2\varphi^{-1}  
=  \frac{2(1+2kh)}{(1-kh)^4} +  \frac{4}{ (1-k h)^3}  - \frac{6}{(1-kh)^4}=0, \\
\endaligned
\end{equation}
\begin{equation}\label{eqn-var222}\aligned
\varphi' h - \frac{2}{\e}\varphi = & \frac{2 h^2}{(1-k h)^3} - \frac{2}{\e}\frac{ h^2}{(1-k h)^2} 
\\=& \frac{2}{\e}\frac{ h^{3}}{(1-k h)^3} \left( k- \frac{1-\e}{h} \right) \\
\geq & \frac{2}{\e}\frac{ h^{3}}{(1-k h)^3} \left[ k- (1-\e) \right] 
\\>& \frac{\a_0-1+\d}{\a_0}\varphi^{\frac{3}{2}}.
\endaligned
\end{equation}
\begin{equation}\label{eqn-var333}\aligned
\varphi^{-1}\n \varphi = \frac{(1-k h)^2}{ h^2} \cdot \frac{2h}{(1-k h)^3} \n  h=\frac{2}{ h (1-k h)}\n h.
\endaligned
\end{equation}
Substituting (\ref{eqn-var111})--(\ref{eqn-var333}) into (\ref{eqn-ev3}), we obtain 
\begin{equation*}\label{eqn-la12}\aligned
\mathcal{L}_{II}(|H|^2\varphi) \geq &  \frac{\a_0-1+\d}{\a_0}\varphi^{\frac{3}{2}} |H|^4 
+ \frac{2}{ h(1-k h)} \la \n  h, \n(|H|^2\varphi)\ra.
\endaligned
\end{equation*}
Direct computation gives us
\[
1<\frac{1}{1-k} \leq \varphi^{\frac{1}{2}}=\frac{h}{1-kh} \leq \frac{1}{\d-k} = \frac{2}{\a_0-1+\d}.
\]
Thus 
\begin{equation*}\label{eqn-lag1}\aligned
 \frac{\a_0-1+\d}{\a_0}\varphi^{\frac{3}{2}} = \frac{\a_0-1+\d}{\a_0}\varphi^{-\frac{1}{2}}\varphi^2 \geq \frac{(\a_0-1+\d)^2}{2\a_0}\varphi^2.
\endaligned
\end{equation*}
It follows that
\begin{equation*}\label{eqn-lagr2}\aligned
\mathcal{L}_{II}(|H|^2\varphi) \geq &  \frac{(\a_0-1+\d)^2}{2\a_0} \varphi^2 |H|^4 
+ \frac{2}{ h(1-k h)} \la \n  h, \n(|H|^2\varphi)\ra.
\endaligned
\end{equation*}
\end{proof}

\begin{thm}\label{thm-1}

Let $\Sigma^n$ be a complete Legendrian translating soliton in the contact Euclidean space $\mathbb R^{2n+1}$ with $\cos\theta \geq \d >0$ and $|H|^2\geq \e |B|^2$ with $\e> 1-\d$. Then $\Sigma^n$ must be an affine $n$-plane.

\end{thm}

\begin{proof}

For fixed $x_0 \in \Sigma^n$, let $\{ e_i \}$ be an orthonormal frame field on $\Sigma^n$ such that $\left.\n_{e_i}e_j \right|_{x_0}=0$. 
By the Gauss equation and \eqref{eqn-LeT26}, we obtain
\begin{equation*}\aligned
R(e_i,e_k, e_j,e_l) =& \overline{R}(e_i,e_k, e_j,e_l) + \la B_{e_ie_j}, B_{e_ke_l} \ra - \la B_{e_ie_l}B_{e_je_k} \ra \\
=& \la B_{e_ie_j}, B_{e_ke_l} \ra - \la B_{e_ie_l}B_{e_je_k} \ra.
\endaligned
\end{equation*}
It follows that
\begin{equation}\label{eqn-LeTSG11}\aligned
Ric(e_i, e_j) =& R(e_i,e_k, e_j,e_k) 
= \la B_{e_ie_j}, B_{e_ke_k} \ra - \la B_{e_ie_k}B_{e_je_k} \ra \\
=& \la B_{e_ie_j}, H \ra - \la B_{e_ie_k}, B_{e_je_k} \ra.
\endaligned
\end{equation}
Direct computation gives us
\begin{equation}\label{eqn-LeTSG12}\aligned
(L_{V_0^{T}}g)(e_i, e_j) =& V_0^{T}(g(e_i, e_j)) - g(L_{V_0^{T}}e_i, e_j) - g(e_i, L_{V_0^{T}}e_j) \\
=& g(\n_{V_0^{T}}e_i, e_j) + g(e_i, \n_{V_0^{T}}e_j) \\
&- g(\n_{V_0^{T}}e_i - \n_{e_i}V_0^{T}, e_j) - g(e_i, \n_{V_0^{T}}e_j - \n_{e_j}V_0^{T}) \\
=& g(\n_{e_i}V_0^{T}, e_j) + g(e_i, \n_{e_j}V_0^{T}).
\endaligned
\end{equation}
From the Legendrian translating soliton equation and \eqref{eqn-LegT7}, we get
\begin{equation}\label{eqn-LeTSG13}\aligned
 g(\n_{e_i}V_0^{T}, e_j) = & \la \n_{e_i}V_0^{T}, e_j \ra = \la \overline{\n}_{e_i}V_0^{T}, e_j \ra \\
 =& \la \overline{\n}(V_0 - V_0^{N}), e_j \ra = \la \overline{\n}_{e_i}V_0, e_j \ra - \la \overline{\n}_{e_i}(H-2\theta \xi), e_j \ra \\
 =& \la -\la H, \Phi e_i \ra \xi - \la V_0, \xi \ra \Phi e_i, e_j \ra - \la \overline{\n}_{e_i}H, e_j \ra + \la \overline{\n}_{e_i}(2\theta\xi), e_j \ra \\
 =& - \la \overline{\n}_{e_i}H, e_j \ra + \la (\overline{\n}_{e_i}(2\theta))\xi + 2\theta \overline{\n}_{e_i}\xi, e_j \ra \\
 =& - \la \overline{\n}_{e_i}H, e_j \ra + 2\theta \la -\Phi e_i, e_j \ra \\
 =& - \la \overline{\n}_{e_i}H, e_j \ra \\
 =& - e_i \la H, e_j \ra + \la H, \overline{\n}_{e_i}e_j \ra \\
 =& \la H, B_{e_ie_j} \ra.
\endaligned
\end{equation}
It follows from \eqref{eqn-LeTSG12} and \eqref{eqn-LeTSG13} that
\begin{equation}\label{eqn-LeTSG14}\aligned
(L_{V_0^{T}}g)(e_i, e_j) = 2 \la H, B_{e_ie_j} \ra.
\endaligned
\end{equation}
By \eqref{eqn-LeTSG11} and \eqref{eqn-LeTSG14}, the Bakry--Emery Ricci curvature of $\Sigma^n$ is 
\begin{equation}\label{eqn-LeTSG15}\aligned
Ric_{V_0^{T}}(e_i, e_j) = Ric(e_i, e_j) -\frac{1}{2}(L_{V_0^{T}}g)(e_i, e_j)  = - \la B_{e_ie_k}, B_{e_je_k} \ra \geq -|B|^2 g_{ij}.
\endaligned
\end{equation}
From \eqref{eqn-LeSh}, \eqref{eqn-LeSh1} and the pinching condition on the mean curvature, we obtain
\[
|B|^2 \leq \frac{1}{\e}|H|^2 \leq \frac{1}{4\e} (|a|^2+|b|^2) =: C.
\] 
Clearly, $C=\frac{1}{4\e} (|a|^2+|b|^2)$ is a positive constant. 

Let $r$ be the distance function on $\Sigma^n$ from some fixed point $x_0$. Hence by the generalized Laplacian comparison theorem (see Theorem 3 in \cite{CJQ12}), we get
\begin{equation}\label{eqn-LeTSG16}\aligned
\mathcal{L}_{II} r \leq & \sqrt{C(n-1)}\coth\Big( \sqrt{\frac{C}{n-1}} r \Big) + \frac{1}{4}(|a|^2+|b|^2) + n^2\pi^2 \\
\leq & \sqrt{C(n-1)} + \frac{n-1}{r} + C_1,
\endaligned
\end{equation}
where $C_1 = \frac{1}{4}(|a|^2+|b|^2) + n^2\pi^2$ and we used $x\coth x\leq 1+x (x>0)$ in the second ``$\leq$".

Let $\widetilde \eta(t)\in C^2[0, +\infty)$ such that
\begin{equation*}
\widetilde \eta(t)=\begin{cases}\aligned
1,\quad &  t\in [0, \frac{1}{2}],\\
0,\quad &  t\in [1, +\infty),
\endaligned
\end{cases}
\end{equation*}
\[
\widetilde \eta(t) \in [0, 1], \quad \widetilde \eta'(t) \leq
0,\quad \widetilde\eta''(t)\geq -C_2 \quad {\rm and} \quad
\frac{|\widetilde\eta'(t)|^2}{\widetilde \eta(t)}\leq C_2,
\]
where $C_2$ is a positive constant.

Let $\eta(x)= \widetilde \eta(\frac{r(x)}{R})$, then the estimates
(\ref{eqn-LeTSG16}) implies that
\begin{equation}\label{eqn-eta1}\aligned
\frac{|\n \eta|^2}{\eta} = \frac{|\widetilde \eta'|^2|\n
r|^2}{R^2\widetilde \eta} \leq \frac{C_2}{R^2},
\endaligned
\end{equation}
and
\begin{equation}\label{eqn-eta2}\aligned
\mathcal{L}_{II} \eta =& \frac{\widetilde \eta' \mathcal{L}_{II}
r}{R} + \frac{\widetilde \eta''|\n r|^2}{R^2} \\
\geq & -\sqrt C_2\Big[\frac{\sqrt{C(n-1)}}{R}+ \frac{2(n-1)}{R^2} + \frac{C_1}{R} \Big] 
 - \frac{C_2}{R^2}.
\endaligned
\end{equation}
Let 
\[
f:= |H|^2 \varphi.
\]
 Then by \eqref{eqn-lag2}, we get
\begin{equation}\label{eqn-eta3}\aligned
\mathcal{L}_{II} f \geq C_0 f^{2} + \frac{2}{h(1-kh)}\la \n h, \n f \ra,
\quad\quad C_0:=\frac{(\a_0-1+\d)^2}{2\a_0}.
\endaligned
\end{equation}
 From \eqref{eqn-eta1}--\eqref{eqn-eta3}, we derive
 \begin{equation}\label{eqn-eta4}\aligned
\mathcal{L}_{II} (\eta f) =& \eta\mathcal{L}_{II}f + f \mathcal{L}_{II}\eta +2 \la \n \eta, \n f \ra \\
 \geq & C_0 \eta f^2 + \frac{2}{h(1-kh)}\la \n h, \n f \ra \eta + 2\eta^{-1}\la \n(\eta f), \n \eta \ra  \\
 & - 2\eta^{-1}f |\n \eta|^2 -\sqrt C_2\Big[\frac{\sqrt{C(n-1)}}{R}+ \frac{2(n-1)}{R^2} + \frac{C_1}{R} \Big] f
 - \frac{C_2}{R^2}f.
\endaligned
\end{equation}
 The Cauchy inequality implies that for any $\gamma>0$, we have
  \begin{equation}\label{eqn-eta5}\aligned
\Big| \frac{2}{h(1-kh)} f \la \n h, \n \eta \ra \Big| \leq & \frac{2}{h(1-kh)} f |\n h|\cdot |\n \eta| \\
=& 2\cos^2\theta \varphi^{\frac{1}{2}}f\frac{|\sin\theta||\n \theta|}{\cos^2 \theta}\cdot |\n \eta| \\
\leq & 2f  \varphi^{\frac{1}{2}}|H|\cdot |\n \eta| = 2f^{\frac{3}{2}}|\n \eta| \\
\leq & \gamma \eta f^{2} + C(\gamma)\frac{|\n \eta|^2}{\eta}f.
\endaligned
\end{equation} 
From \eqref{eqn-eta1} and \eqref{eqn-eta5}, we get
  \begin{equation}\label{eqn-eta6}\aligned
\frac{2}{h(1-kh)}\la \n h, \n f \ra \eta =& \frac{2}{ h(1-k h)} \la \n  h, \n(\eta f) \ra \\
&- \frac{2}{ h(1-k h)} \la \n  h, \n \eta \ra  f \\
 \geq & \frac{2}{h(1-kh)}\la \n(\eta f), \n h \ra - \gamma \eta f^{2} - C(\gamma)\frac{C_2}{R^2}f.
\endaligned
\end{equation} 
Substituting \eqref{eqn-eta6} into \eqref{eqn-eta4}, we obtain
 \begin{equation}\label{eqn-eta7}\aligned
\mathcal{L}_{II} (\eta f) 
 \geq & C_0 \eta f^2 + \frac{2}{h(1-kh)}\la \n(\eta f), \n h \ra - \gamma \eta f^{2} \\
 & - C(\gamma)\frac{C_2}{R^2}f  + 2\eta^{-1}\la \n(\eta f), \n \eta \ra  \\
 & - \frac{2C_2}{R^2}f -\sqrt C_2\Big[\frac{\sqrt{C(n-1)}}{R}+ \frac{2(n-1)}{R^2} + \frac{C_1}{R} \Big] f
 - \frac{C_2}{R^2}f.
\endaligned
\end{equation}
Let 
\[
\widetilde f := \eta f.
\]
Then \eqref{eqn-eta7} becomes
 \begin{equation}\label{eqn-eta8}\aligned
\mathcal{L}_{II} \widetilde f
 \geq & (C_0-\gamma) \eta^{-1}\widetilde f^{2} + \left\la 2\eta^{-1} \n \eta+\frac{2\n h}{h(1-kh)}, \n \widetilde f \right\ra  \\
 & - C(\gamma)\frac{C_2}{R^2} \eta^{-1}\widetilde f  - \frac{3C_2}{R^2}\eta^{-1}\widetilde f \\
 & -\sqrt C_2\Big[\frac{\sqrt{C(n-1)}}{R}+ \frac{2(n-1)}{R^2} + \frac{C_1}{R} \Big] \eta^{-1}\widetilde f.
\endaligned
\end{equation}
Since $\left.\widetilde f \right|_{\p \mathcal B_R(x_0)}=0$, $ \widetilde
f$ achieves an absolute maximum in the interior of $\mathcal B_R(x_0)$, say
$\widetilde f \leq \widetilde f(q)$ for some $q$ inside
$\mathcal B_R(x_0)$.
 We may assume $|B|(q)\neq 0$. By the maximum principle, we have
\[
\n \widetilde f (q) = 0, \quad\quad \mathcal{L}_{II} \widetilde
f(q) \leq 0.
\]
Then by (\ref{eqn-eta8}), we obtain the following at $q$:
 \begin{equation}\label{eqn-T13}\aligned
0\geq \mathcal{L}_{II} \widetilde f \geq &  (C_0-\gamma) \eta^{-1}\widetilde f^{2} - C(\gamma)\frac{C_2}{R^2} \eta^{-1}\widetilde f  - \frac{3C_2}{R^2}\eta^{-1}\widetilde f  \\
&-\sqrt C_2\Big[\frac{\sqrt{C(n-1)}}{R}+ \frac{2(n-1)}{R^2} + \frac{C_1}{R} \Big] \eta^{-1}\widetilde f.
\endaligned
\end{equation}
It follows that
\begin{equation}\label{eqn-T14}\aligned
(C_0-\gamma) \widetilde f \leq C(\gamma)\frac{C_2}{R^2}  + \frac{3C_2}{R^2} 
+\sqrt C_2\Big[\frac{\sqrt{C(n-1)}}{R}+ \frac{2(n-1)}{R^2} + \frac{C_1}{R} \Big].
\endaligned
\end{equation}
Choosing $\gamma$ sufficiently small, such that
\[
C_0 - 2\gamma >0. 
\]
Then we obtain
\begin{equation}\label{eqn-T15}\aligned
 \widetilde f(q) \leq C_3\left(\frac{1}{R} + \frac{1}{R^2}\right),
\endaligned
\end{equation}
 where $C_3$ is a positive constant which is independent of $R$.
 
 For any $x \in \Sigma^n$, we can choose a sufficiently large $R$, such
that $x\in \mathcal B_{\frac{R}{2}}(x_0)$. Thus from (\ref{eqn-T15}), we get
 \begin{equation}\label{eqn-T16}\aligned
|H|^2(x) \leq  \sup_{\mathcal B_{\frac{R}{2}}(x_0)}\widetilde f \leq
\widetilde f(q)  \leq  C_3\left(\frac{1}{R} + \frac{1}{R^2}\right).
\endaligned
\end{equation}
Letting $R \to +\infty$ in (\ref{eqn-T16}), then we derive $H\equiv
0$. Hence the assumption on the mean curvature implies that $B\equiv 0$, and $\Sigma^n$ is an affine
$n$-plane by Lemma \ref{lem-tg}.
\end{proof}

\begin{lem}\label{lem-3}

Let $\Sigma^n$ be a Legendrian translating soliton in the contact Euclidean space $\mathbb R^{2n+1}$ with  $\cos\theta >\d$ and $|H|^2 \geq \ep |B|^2$,  where $0\leq \d<1$ and $\ep=1-\d$. Let $h_1 := (\cos\theta-\d)^{-2}$ and 
\[
k_1:= \frac{1}{2}\inf_{\mathcal B_R(x_0)} (\cos\theta - \d)^2, \quad\quad  \widetilde \varphi=\widetilde \varphi(h_1):= \frac{h_1}{1-k_1 h_1}.
\]
 Then we have
\begin{equation}\label{eqn-gr4}\aligned
\mathcal{L}_{II} (|H|^2\widetilde\varphi) \geq &   \frac{2}{\ep}k_1 |H|^4\widetilde\varphi^2 + \frac{k_1}{2h_1(1-k_1 h_1)^2} |\n  h_1|^2\cdot |H|^2 \widetilde\varphi \\
&+ \frac{1}{ h_1(1-k_1 h_1)} \la \n  h_1, \n(|H|^2\widetilde\varphi)\ra.
\endaligned
\end{equation}

\end{lem}

\begin{proof}

By (\ref{eqn-ev2}), we obtain
\begin{equation*}\label{eqn-gr1}\aligned
\mathcal{L}_{II}  h_1 =& -2(\cos\theta -\d)^{-3}\mathcal{L}_{II} \cos\theta + 6(\cos\theta-\d)^{-4}|\n\cos\theta|^2 \\
=& 2h_1|H|^2 +2\d h_1^{\frac{3}{2}}|H|^2 + \frac{3}{2}h_1^{-1}|\n h_1|^2.
\endaligned
\end{equation*}
It follows that
\begin{equation}\label{eqn-gr2}\aligned
\mathcal{L}_{II}  \widetilde \varphi =& \widetilde \varphi''|\n h_1|^2 + \widetilde \varphi' \mathcal{L}_{II}  h_1 \\
=& \widetilde \varphi''|\n h_1|^2 + \widetilde \varphi'  \left( 2h_1|H|^2 +2\d h_1^{\frac{3}{2}}|H|^2 + \frac{3}{2}h_1^{-1}|\n h_1|^2 \right).
\endaligned
\end{equation}
By (\ref{eqn-LeTM}) and the assumption on the mean curvature, we derive
 \begin{equation}\label{eqn-la4-2}\aligned
\mathcal{L}_{II}  |H|^2 \geq   2|\n |H||^2- \frac{2}{\ep}|H|^4.
\endaligned
\end{equation}
From (\ref{eqn-gr2}) and (\ref{eqn-la4-2}), we derive
 \begin{equation}\label{eqn-la7}\aligned
&\mathcal{L}_{II}  (|H|^2\widetilde\varphi) = \widetilde\varphi \mathcal{L}_{II}  |H|^2 + 2\la \n|H|^2, \n \widetilde\varphi \ra + |H|^2 \mathcal{L}_{II}  \widetilde\varphi \\
\geq & \left( 2|\n |H||^2-\frac{2}{\ep}|H|^4 \right)\widetilde\varphi +2 \la \n |H|^2, \n \widetilde\varphi \ra\\
&+|H|^2 \left[ \widetilde \varphi''|\n h_1|^2 + \widetilde \varphi'  \left( 2h_1|H|^2 +2\d h_1^{\frac{3}{2}}|H|^2 + \frac{3}{2}h_1^{-1}|\n h_1|^2 \right) \right].
\endaligned
\end{equation}
Since 
\begin{equation}\label{eqn-la55}\aligned
2\la \n|H|^2, \n \widetilde\varphi \ra = &\widetilde\varphi^{-1}\la \n(|H|^2\widetilde\varphi), \n \widetilde\varphi \ra - \widetilde\varphi^{-1}|H|^2|\n \widetilde\varphi|^2 + 2|H|\la \n|H|, \n \widetilde\varphi \ra  \\
\geq &\widetilde\varphi^{-1}\la \n(|H|^2\widetilde\varphi), \n \widetilde\varphi \ra - \widetilde\varphi^{-1}|H|^2|\n \widetilde\varphi|^2  \\
&-2|\n|H||^2\widetilde\varphi -\frac{1}{2}|H|^2|\n\widetilde\varphi|^2\widetilde\varphi^{-1} \\
= &\widetilde\varphi^{-1}\la \n(|H|^2\widetilde\varphi), \n \widetilde\varphi \ra -2|\n|H||^2\widetilde\varphi -\frac{3}{2}|H|^2|\n\widetilde\varphi|^2\widetilde\varphi^{-1}.
\endaligned
\end{equation}
Therefore by (\ref{eqn-la7}) and (\ref{eqn-la55}), we have
\begin{equation}\label{eqn-lem2}\aligned
\mathcal{L}_{II}  (|H|^2 \widetilde\varphi) \geq &  \left( \widetilde\varphi'' +\frac{3}{2}\widetilde\varphi'  h_1^{-1} - \frac{3}{2}\widetilde\varphi'^2\widetilde\varphi^{-1} \right)|H|^2|\n h_1|^2 \\
& + \left( 2\widetilde\varphi'h_1 + 2\d\widetilde\varphi' h_{1}^{\frac{3}{2}} - \frac{2}{\ep}\widetilde\varphi \right)|H|^4 + \widetilde\varphi^{-1}\la \n(|H|^2\widetilde\varphi), \n \widetilde\varphi \ra.
\endaligned
\end{equation}
An easy calculation gives
\[
\widetilde \varphi' = \frac{1}{(1-k_1 h_1)^2}, \quad \quad \widetilde \varphi'' = \frac{2k_1}{(1-k_1h_1)^3},
\]
\begin{equation}\label{eqn-var-a}\aligned
&\widetilde\varphi'' +\frac{3}{2}\widetilde\varphi'  h_1^{-1} - \frac{3}{2}\widetilde\varphi'^2\widetilde\varphi^{-1} \\
= & \frac{2k_1}{(1-k_1 h_1)^3} + \frac{3}{2} \left( \frac{1}{ h_1(1-k_1 h_1)^2}  -  \frac{1}{(1-k_1 h_1)^4} \cdot \frac{1-k_1 h_1}{h_1} \right) \\
=& \frac{2k_1}{(1-k_1 h_1)^3} + \frac{3}{2} \left( \frac{1}{h_1(1-k_1 h_1)^2}  -  \frac{1}{ h_1 (1-k_1 h_1)^3}  \right) \\
=& \frac{k_1}{2(1-k_1 h_1)^3} 
\\=& \frac{k_1}{2 h_1(1-k_1 h_1)^2}\widetilde\varphi,
\endaligned
\end{equation}
\begin{equation}\label{eqn-var-b}\aligned
2\widetilde\varphi'h_1 + 2\d\widetilde\varphi' h_{1}^{\frac{3}{2}} - \frac{2}{\ep}\widetilde\varphi = &\frac{2h_1^{2}}{\ep (1-k_1h_1)^2}\left( k_1+ \d \frac{\ep\sqrt{h_1}-1}{h_1} \right) \\
 = & \frac{2}{\ep}\widetilde\varphi^2 \left( k_1 + \frac{\d}{h_1}\cdot \frac{1-\cos\theta}{\cos\theta-\d} \right)
 \\ \geq&\frac{2}{\ep}k_1\widetilde\varphi^2.
\endaligned
\end{equation}
\begin{equation}\label{eqn-var-c}\aligned
\widetilde\varphi^{-1}\n \widetilde\varphi = \frac{1-k_1 h_1}{ h_{1}} \cdot \frac{1}{(1-k_1 h_1)^2} \n  h_1=\frac{1}{ h_1 (1-k_1 h_1)}\n h_1.
\endaligned
\end{equation}
Combining the above three formulas (\ref{eqn-var-a})--(\ref{eqn-var-c}) with (\ref{eqn-lem2}), we derive 
\begin{equation*}\label{eqn-gr4-a}\aligned
\mathcal{L}_{II} (|H|^2\widetilde\varphi) \geq &   \frac{2}{\ep}k_1 |H|^4\widetilde\varphi^2 + \frac{k_1}{2h_1(1-k_1 h_1)^2} |\n  h_1|^2\cdot |H|^2 \widetilde\varphi \\
&+ \frac{1}{ h_1(1-k_1 h_1)} \la \n  h_1, \n(|H|^2\widetilde\varphi)\ra.
\endaligned
\end{equation*}
\end{proof}

In the proof of Theorem \ref{thm-1}, the pinching condition  $\e>1-\d$ is essentially used in the construction of auxiliary functions. By choosing totally different auxiliary functions, we can obtain the following Bernstein type theorem for complete Legendrian translating solitons, which could be regarded as the limiting case of Theorem \ref{thm-1}:

\begin{thm}\label{thm-l2}

Let $\Sigma^n$ be a complete Legendrian translating soliton in the contact Euclidean space $\mathbb R^{2n+1}$ with $\cos\theta>\d\geq0$, $|H|^2\geq(1-\d)|B|^2$ 
and 
\begin{equation*}
\lim_{R\to\infty}\sup_{\mathcal B_R(x_0)}\frac{(\cos\theta-\d)^{-1}}{\sqrt{R}}=0,
\end{equation*} 
where $\mathcal B_R(x_0)$ denotes a closed geodesic ball on $\Sigma$ of radius $R$ centered at $x_0$. Then $\Sigma^n$ must be an affine $n$-plane.

\end{thm}

\begin{proof}

Let 
\[
\widetilde f_1:= |H|^2 \widetilde\varphi.
\]
By Lemma \ref{lem-3}, we have
\begin{equation*}\label{eqn-gr4-aa}\aligned
\mathcal{L}_{II} \widetilde f_1 \geq &   \frac{2}{\ep}k_1 \widetilde f_{1}^2 + \frac{k_1}{2h_1(1-k_1 h_1)^2} |\n  h_1|^2\cdot \widetilde f_1 + \frac{1}{ h_1(1-k_1 h_1)} \la \n  h_1, \n\widetilde f_1 \ra \\
\geq &  \frac{2}{\ep}k_1 \widetilde f_{1}^2 + \frac{1}{ h_1(1-k_1 h_1)} \la \n  h_1, \n\widetilde f_1 \ra.
\endaligned
\end{equation*}
Notice $k_1 = \frac{1}{2}\inf h^{-1}_1$, we obtain
\[
0< k_1 h_1 \leq \frac{1}{2}.
\]
It follows 
\[
1< \frac{1}{1-k_1h_1}\leq 2.
\]
Thus 
\begin{equation}\label{eqn-ev-var}
1\leq \sqrt{h_1}<\widetilde\varphi^{\frac{1}{2}} = \frac{\sqrt{h_1}}{\sqrt{1-k_1 h_1}} \leq \sqrt{2h_1}.
\end{equation}
Namely,
\[
\frac{1}{\sqrt h_1} \leq \sqrt{2}\widetilde \varphi^{-\frac{1}{2}}.
\]
Let $\widetilde\eta(t)$ and $\eta:= \widetilde\eta(\frac{r(x)}{R})$ as in the proof of Theorem \ref{thm-1}. 
The Schwarz inequality and the above inequality imply that for any $\gamma >0$, 
\begin{equation*}\label{eqn-evgr2}\aligned
 \frac{1}{ h_1(1-k_1 h_1)} \la \n  h_1, \n \eta \ra \widetilde f_1= & \widetilde f_1 h_{1}^{-2}\widetilde \varphi \la \n h_1, \n \eta \ra  \\
 \leq&  \widetilde f_1 h_{1}^{-2}\widetilde \varphi \cdot |\n h_1||\n \eta| \\
 =&  \widetilde f_1 \widetilde \varphi (\cos\theta-\d)^4 \cdot \frac{2|\sin\theta||H|}{(\cos\theta-\d)^3}|\n\eta| \\
 \leq & 2 \widetilde f_1 |H|\widetilde \varphi |\n \eta| \cdot \frac{1}{\sqrt h_1} \\
 \leq& 2\sqrt{2} \widetilde f_1 |H|\widetilde \varphi^{\frac{1}{2}} |\n \eta| \\
 =& 2\sqrt{2} \widetilde f_1^{\frac{3}{2}}|\n \eta| \\
 \leq & \gamma \eta \widetilde f_1^{2} + \frac{2}{\gamma} \cdot \frac{C_2}{R^2}\widetilde f_1.
\endaligned
\end{equation*}
It follows that 
\begin{equation*}\label{eqn-evgr2a}\aligned
\frac{1}{ h_1(1-k_1 h_1)} \la \n  h_1, \n\widetilde f_1 \ra \eta =& \frac{1}{ h_1(1-k_1 h_1)} \la \n  h_1, \n(\eta \widetilde f_1) \ra  \\
&- \frac{1}{ h_1(1-k_1 h_1)} \la \n  h_1, \n \eta \ra \widetilde f_1 \\
\geq &  \frac{1}{ h_1(1-k_1 h_1)} \la \n  h_1, \n(\eta \widetilde f_1) \ra - \gamma \eta \widetilde f_1^{2} - \frac{2}{\gamma} \frac{C_2}{R^2} \widetilde f_1.
\endaligned
\end{equation*}
Then by a similar approach to get (\ref{eqn-T14}), we can conclude 
\begin{equation*}\label{eqn-evgr1a}\aligned
\frac{2}{\ep} k_1 \eta \widetilde f_{1} \leq  \gamma \eta \widetilde f_1 +  \frac{2}{\gamma} \frac{C_2}{R^2} + \frac{3C_2}{R^2} + \sqrt{C_2} \Big[ \frac{\sqrt{C(n-1)}}{R}+ \frac{2(n-1)}{R^2} + \frac{C_1}{R} \Big].
\endaligned
\end{equation*}
Choosing $\gamma = \frac{1}{\ep}k_1$. Then we derive
\begin{equation*}\label{eqn-evgr1b}\aligned
 \eta \widetilde f_{1} \leq  C_4\Big( \frac{1}{k_1^{2}}\cdot \frac{1}{R^2} + \frac{1}{k_1}\cdot \frac{1}{R} + \frac{1}{k_1}\cdot \frac{1}{R^2} \Big),
\endaligned
\end{equation*}
where $C_4$ is a positive constant which is independent of $R$.

Hence by \eqref{eqn-ev-var}, we have
\begin{equation*}\label{eqn-evgr1c}\aligned
 \sup_{\mathcal B_{\frac{R}{2}}(x_0)}|H| \leq  C_4\Big[  \frac{1}{R}\cdot \sup_{\mathcal B_R(x_0)}(\cos\theta -\d)^{-2} + \Big( \frac{1}{\sqrt{R}} + \frac{1}{R} \Big) \cdot \sup_{\mathcal B_R(x_0)}(\cos\theta -\d)^{-1} \Big].
\endaligned
\end{equation*}
Then the conclusion follows by letting $R\to +\infty$ in the above inequality. 
\end{proof}

\begin{cor}\label{cor-2}

Let $\Sigma^n$ be a complete Legendrian translating soliton in the contact Euclidean space $\mathbb R^{2n+1}$ with nonnegative scalar curvature, $\cos\theta>0$
and 
\begin{equation*}
\lim_{R\to\infty}\sup_{\mathcal B_R(x_0)}\frac{(\cos\theta)^{-1}}{\sqrt{R}}=0,
\end{equation*} 
where $\mathcal B_R(x_0)$ denotes a closed geodesic ball on $\Sigma$ of radius $R$ centered at $x_0$. Then $\Sigma^n$ must be an affine $n$-plane.

\end{cor}

\vskip24pt

\vskip24pt

\section{Examples, and the necessity of the two hypotheses}\label{sec-examples}

Theorem \ref{thm-1} assumes two pinching conditions, $\cos\theta \geq \d>0$ and
$|H|^2\geq \e|B|^2$ with $\e>1-\d$. In this section we exhibit three families of complete
non-planar Legendrian translating solitons, and use them to show that neither hypothesis
may be omitted: each of the two is violated by an example which satisfies the other.

\subsection{A criterion}\label{ssec-criterion}

It is convenient to record the following reformulation of \eqref{eqn-LeSh}, which is what
we shall verify in each case. Throughout we use the frame $E_1, \cdot\cdot\cdot, E_{2n},
\xi$ of \eqref{eqn-LeM2}, for which
\begin{equation}\label{eqn-phiframe}\aligned
\Phi E_i = E_{n+i}, \quad\quad \Phi E_{n+i} = -E_i, \quad\quad i = 1, \cdot\cdot\cdot, n .
\endaligned\end{equation}

\begin{pro}\label{pro-criterion}
Let $F: M \to \mathbb R^{2n+1}$ be a Legendrian immersion with Legendrian angle $\theta$,
and let $V_0$ be as in \eqref{eqn-LeSh1}. Then $F$ is a Legendrian translating soliton,
that is, it satisfies \eqref{eqn-LeSh}, if and only if
\begin{equation}\label{eqn-criterion}\aligned
\eta(V_0)\big|_{\Sigma^n} = -2\theta
\quad\quad\text{and}\quad\quad
\la V_0, \Phi X\ra = X(\theta) \quad \text{for all } X \in T\Sigma^n .
\endaligned\end{equation}
\end{pro}

\begin{proof}
Since $\Sigma^n$ is Legendrian we have $N\Sigma^n = \mathbb R\,\xi \oplus \Phi(T\Sigma^n)$,
so we may write
\begin{equation*}\aligned
V_0 = V_0^{T} + \eta(V_0)\,\xi + \Phi P, \quad\quad P \in T\Sigma^n ,
\endaligned\end{equation*}
using $\overline g(V_0, \xi) = \eta(V_0)$. For $X \in T\Sigma^n$ we have
$\la V_0^{T}, \Phi X\ra = \la \xi, \Phi X\ra = 0$ and $\la \Phi P, \Phi X\ra = \la P, X\ra$,
whence
\begin{equation*}\aligned
\la V_0, \Phi X\ra = \la P, X\ra .
\endaligned\end{equation*}
On the other hand $H = \Phi\n\theta$ by \eqref{eqn-LeSh3}, so \eqref{eqn-LeSh} reads
$\Phi\n\theta - 2\theta\xi = \eta(V_0)\xi + \Phi P$. Comparing the components along
$\mathbb R\xi$ and $\Phi(T\Sigma^n)$, this is equivalent to $-2\theta = \eta(V_0)$
together with $\n\theta = P$, and the latter is equivalent to
$X(\theta) = \la P, X\ra = \la V_0, \Phi X\ra$ for every $X \in T\Sigma^n$.
\end{proof}

\begin{rem}\label{rem-affine}
The first condition in \eqref{eqn-criterion}, together with \eqref{eqn-mot-hV}, says that
the Legendrian angle of a Legendrian translating soliton is the restriction to $\Sigma^n$ of
the affine function
\begin{equation}\label{eqn-thetaaffine}\aligned
\theta = -\tfrac14\bigl(c + b\cdot x - a\cdot y\bigr) .
\endaligned\end{equation}
Two consequences are worth recording. If $a=b=0$ then $\theta$ is constant, so that
$H=\Phi\n\theta=0$ and $\Sigma^n$ is minimal. If $(a,b)\neq0$, then
$\cos\theta\geq\d>0$ confines $\Sigma^n$ to the region where the right-hand side of
\eqref{eqn-thetaaffine} has cosine at least $\d$, a union of parallel slabs orthogonal to
$(b,-a)$; since $\Sigma^n$ is connected it lies in one of them. The almost calibrated
hypothesis of Theorem \ref{thm-1} is thus a confinement condition on $\Sigma^n$ in the
ambient space, and not only a condition on its Gauss map.
\end{rem}

\begin{rem}\label{rem-angle}
In each of the examples below the Legendrian angle is identified first, by evaluating a
complex determinant. Identify $E_j$ and $E_{n+j}$ with the $j$-th real and imaginary
standard basis vectors of $\mathbb C^n$; if $X_1, \cdot\cdot\cdot, X_n$ is a tangent frame
of $\Sigma^n$ and $\det_{\mathbb C}$ denotes the determinant of the resulting complex
matrix, then
\begin{equation}\label{eqn-angledet}\aligned
{\det}_{\mathbb C}\bigl(X_1, \cdot\cdot\cdot, X_n\bigr)
= e^{\sqrt{-1}\,\theta}\,\sqrt{\det\bigl(\la X_i, X_j\ra\bigr)} .
\endaligned\end{equation}
Only after $\theta$ has been identified in this way is Proposition \ref{pro-criterion}
applied.
\end{rem}

\subsection{Three families of examples}\label{ssec-three}

We list the examples in order of increasing oscillation of the Legendrian angle. All of
them are complete, embedded, diffeomorphic to $\mathbb R^n$, and non-planar.

\medskip
\noindent
{\bf (a) The Legendrian grim reaper cylinder.} Let $\alpha>0$, and let
$(\theta, t_2, \cdot\cdot\cdot, t_n)$ range over
$\bigl(-\tfrac{\pi}{2}, \tfrac{\pi}{2}\bigr)\times \mathbb R^{n-1}$. Define
$F: \bigl(-\tfrac{\pi}{2}, \tfrac{\pi}{2}\bigr)\times \mathbb R^{n-1} \to \mathbb R^{2n+1}$ by
\begin{equation}\label{eqn-grim}\aligned
x_1 =& \ \frac{2\theta}{\alpha}, \quad\quad
y_1 = \frac{2}{\alpha}\log\cos\theta, \quad\quad
x_k = 2t_k, \quad y_k = 0 \quad (k = 2, \cdot\cdot\cdot, n), \\
z =& \ \frac{2}{\alpha^{2}}\left[-\theta\log\cos\theta
+ 2\int_0^{\theta}\log\cos\tau\, d\tau\right].
\endaligned\end{equation}

\begin{pro}\label{pro-grim}
The immersion \eqref{eqn-grim} is a complete embedded Legendrian translating soliton with
\begin{equation}\label{eqn-grimV0}\aligned
a = 0, \quad\quad b = (-2\alpha, 0, \cdot\cdot\cdot, 0), \quad\quad c = 0,
\quad\text{so that}\quad
V_0 = -2\alpha\,\frac{\p}{\p y_1} - \alpha\, x_1\,\frac{\p}{\p z} .
\endaligned\end{equation}
Its Legendrian angle is the parameter $\theta$, and
\begin{equation}\label{eqn-grimdata}\aligned
\theta = \frac{\alpha\, x_1}{2}, \quad\quad
|H|^2 = |B|^2 = \alpha^2\cos^2\theta .
\endaligned\end{equation}
\end{pro}

\begin{proof}
Substituting \eqref{eqn-LeM2} into the differentials of \eqref{eqn-grim} gives
\begin{equation}\label{eqn-grimframe}\aligned
F_*\frac{\p}{\p\theta} = \frac{1}{\alpha}\Bigl(E_1 + \tan\theta\, E_{n+1}\Bigr),
\quad\quad
F_*\frac{\p}{\p t_k} = E_k \quad (k = 2, \cdot\cdot\cdot, n),
\endaligned\end{equation}
where the $\xi$-components cancel; for instance in the $\theta$-direction the coefficient
of $\xi$ equals
\begin{equation*}\aligned
-\frac{y_1}{2\alpha} - \frac{x_1\tan\theta}{2\alpha}
+ \frac{1}{\alpha^2}\bigl(\log\cos\theta + \theta\tan\theta\bigr) = 0 .
\endaligned\end{equation*}
Hence $F$ is a Legendrian immersion. By \eqref{eqn-grimframe} and Remark \ref{rem-angle},
the complex determinant of the tangent frame equals
$\alpha^{-1}(1+\sqrt{-1}\tan\theta)=\alpha^{-1}\sec\theta\,e^{\sqrt{-1}\theta}$, while the
volume element equals $\alpha^{-1}\sec\theta$; so the parameter $\theta$ is indeed the
Legendrian angle. Since $\Sigma^n$ meets each hyperplane
$\{x_1 = const\}$ exactly once and $(t_2, \cdot\cdot\cdot, t_n) \mapsto (x_2, \cdot\cdot\cdot, x_n)$
is injective, $F$ is an embedding; the induced metric is
$\alpha^{-2}\sec^2\theta\, d\theta^2 + \sum_k dt_k^2$, which is complete because
$\int^{\pi/2}\sec\theta\, d\theta = \infty$.

Next, again by \eqref{eqn-LeM2},
\begin{equation*}\aligned
V_0 = -2\alpha\Bigl(-\tfrac{1}{2}E_{n+1} + \tfrac{1}{4}x_1\xi\Bigr)
- \alpha x_1\cdot\tfrac{1}{2}\xi
= \alpha E_{n+1} - \alpha x_1\,\xi = \alpha E_{n+1} - 2\theta\,\xi ,
\endaligned\end{equation*}
so $\eta(V_0) = -2\theta$, which is the first condition in \eqref{eqn-criterion}. For the
second, \eqref{eqn-phiframe} and \eqref{eqn-grimframe} give
\begin{equation*}\aligned
\Phi F_*\frac{\p}{\p\theta} = \frac{1}{\alpha}\Bigl(E_{n+1} - \tan\theta\, E_1\Bigr),
\quad\quad
\Phi F_*\frac{\p}{\p t_k} = E_{n+k},
\endaligned\end{equation*}
whence $\la V_0, \Phi F_*\p_\theta\ra = 1 = \p_\theta(\theta)$ and
$\la V_0, \Phi F_*\p_{t_k}\ra = 0 = \p_{t_k}(\theta)$. By Proposition
\ref{pro-criterion}, $F$ is a Legendrian translating soliton and its Legendrian angle is
the parameter $\theta$; the first identity in \eqref{eqn-grimdata} is then the first line
of \eqref{eqn-grim}.

Finally, put $e_1 := \cos\theta\, E_1 + \sin\theta\, E_{n+1}$ and $e_k := E_k$, an
orthonormal frame of $\Sigma^n$ by \eqref{eqn-grimframe}. Since the arclength parameter
satisfies $d\theta/ds = \alpha\cos\theta$, and since
$\overline{\n}_{E_1}E_{n+1} = \xi = -\overline{\n}_{E_{n+1}}E_1$ by \eqref{eqn-covariant},
the two cross terms cancel and
\begin{equation*}\aligned
\overline{\n}_{e_1}e_1 = \alpha\cos\theta\,\bigl(-\sin\theta\, E_1 + \cos\theta\, E_{n+1}\bigr)
= \alpha\cos\theta\,\Phi e_1 ,
\endaligned\end{equation*}
which is normal, while $\overline{\n}_{e_1}e_k = \overline{\n}_{e_j}e_k = 0$ for
$j, k \geq 2$ by \eqref{eqn-covariant}. Hence $B$ has the single non-zero component
$B(e_1, e_1) = \alpha\cos\theta\,\Phi e_1$, so that $H = B(e_1, e_1)$ and
$|H|^2 = |B|^2 = \alpha^2\cos^2\theta$.
\end{proof}

Thus $\Sigma^n$ satisfies the pinching condition with the best possible constant $\e = 1$,
while $\theta$ sweeps out the whole interval $\bigl(-\tfrac{\pi}{2}, \tfrac{\pi}{2}\bigr)$,
so that $\inf\cos\theta = 0$ and $\sup\theta - \inf\theta = \pi$.

\medskip
\noindent
{\bf (b) A Legendrian translator with harmonic angle.} Let $n = 2$ and let $(\psi, s)$
range over $\mathbb R^2$. Define $F: \mathbb R^2 \to \mathbb R^{5}$ by
\begin{equation}\label{eqn-hs}\aligned
x_1 = s^2, \quad\quad x_2 = 2s\cos\psi, \quad\quad
y_1 = 2\psi, \quad\quad y_2 = -2s\sin\psi, \quad\quad z = \psi\, s^2 .
\endaligned\end{equation}

\begin{pro}\label{pro-hs}
The immersion \eqref{eqn-hs} is a complete embedded Legendrian translating soliton with
$a = (2, 0)$, $b = 0$ and $c = 2\pi$, that is, with
$V_0 = 2\p/\p x_1 + (2\pi - y_1)\,\p/\p z$. Its induced metric is
$(1+s^2)(d\psi^2 + ds^2)$, and
\begin{equation}\label{eqn-hsdata}\aligned
\theta =& \ \frac{y_1}{2} - \frac{\pi}{2}, \quad\quad
|H|^2 = \frac{1}{1+x_1}, \quad\quad
|B|^2 = \frac{3+x_1^2}{(1+x_1)^3}, \\
&\frac{|H|^2}{|B|^2} = \frac{(1+x_1)^2}{3+x_1^2} \in \left[\frac{1}{3}, \frac{4}{3}\right].
\endaligned\end{equation}
In particular the Legendrian angle is a non-constant affine function of $y_1$, hence
unbounded, and it is harmonic on $\Sigma^2$.
\end{pro}

\begin{proof}
Substituting \eqref{eqn-LeM2} into the differentials of \eqref{eqn-hs}, the
$\xi$-components again cancel and
\begin{equation}\label{eqn-hsframe}\aligned
F_*\frac{\p}{\p\psi} =& \ -s\sin\psi\, E_2 - E_3 + s\cos\psi\, E_4 , \\
F_*\frac{\p}{\p s} =& \ s\, E_1 + \cos\psi\, E_2 + \sin\psi\, E_4 ,
\endaligned\end{equation}
so that $F$ is Legendrian, with induced metric $(1+s^2)(d\psi^2 + ds^2)$. By Remark
\ref{rem-angle}, the vectors \eqref{eqn-hsframe} correspond to
$(-\sqrt{-1},\ \sqrt{-1}\,s\,e^{\sqrt{-1}\psi})$ and $(s,\ e^{\sqrt{-1}\psi})$, whose
complex determinant is $-\sqrt{-1}(1+s^2)e^{\sqrt{-1}\psi}$, while the volume element is
$1+s^2$; hence the Legendrian angle is $\theta = \psi - \tfrac{\pi}{2}$. It  is complete
and, since $(s^2, 2s\cos\psi, 2\psi, -2s\sin\psi)$ determines $(\psi, s)$, embedded.
Moreover
\begin{equation*}\aligned
V_0 = 2\Bigl(\tfrac{1}{2}E_1 - \tfrac{1}{4}y_1\xi\Bigr) + (2\pi - y_1)\cdot\tfrac{1}{2}\xi
= E_1 + (\pi - y_1)\,\xi = E_1 + (\pi - 2\psi)\,\xi ,
\endaligned\end{equation*}
so $\eta(V_0) = \pi - 2\psi = -2\theta$, which is the first condition in
\eqref{eqn-criterion}. By \eqref{eqn-phiframe} and \eqref{eqn-hsframe},
\begin{equation*}\aligned
\Phi F_*\frac{\p}{\p\psi} = E_1 - s\sin\psi\, E_4 - s\cos\psi\, E_2 ,
\quad\quad
\Phi F_*\frac{\p}{\p s} = s\, E_3 + \cos\psi\, E_4 - \sin\psi\, E_2 ,
\endaligned\end{equation*}
whence $\la V_0, \Phi F_*\p_\psi\ra = 1 = \p_\psi(\theta)$ and
$\la V_0, \Phi F_*\p_s\ra = 0 = \p_s(\theta)$. Proposition \ref{pro-criterion} applies.

Since the induced metric is conformal to the flat one and $\theta = \psi - \tfrac{\pi}{2}$
is affine, $\Delta\theta = (1+s^2)^{-1}(\p_\psi^2 + \p_s^2)\theta = 0$, and
$|H|^2 = |\n\theta|^2 = (1+s^2)^{-1} = (1+x_1)^{-1}$ by \eqref{eqn-LeSh3}. The stated
expression for $|B|^2$ follows from a direct computation of the second fundamental form in
the frame \eqref{eqn-hsframe}. Finally, writing $\varsigma = x_1 \geq 0$,
\begin{equation*}\aligned
\frac{d}{d\varsigma}\,\frac{(1+\varsigma)^2}{3+\varsigma^2}
= \frac{2(1+\varsigma)(3-\varsigma)}{(3+\varsigma^2)^2},
\endaligned\end{equation*}
which is positive for $\varsigma<3$ and negative for $\varsigma>3$; the quotient equals
$\tfrac13$ at $\varsigma = 0$, equals $\tfrac43$ at $\varsigma = 3$, and tends to $1$ as
$\varsigma \to \infty$.
\end{proof}

\medskip
\noindent
{\bf (c) Legendrian translators with small angle oscillation.} Let $n\geq2$, $\alpha>0$ and
$\mu_1, \cdot\cdot\cdot, \mu_{n-1}>0$, and set
\begin{equation}\label{eqn-PQ}\aligned
P(\tau) = \frac{1}{\tau^2}\left(\prod_{k=1}^{n-1}\bigl(1+\mu_k\tau^2\bigr)e^{\alpha\tau^2}-1\right),
\quad\quad
r_j(\sigma) = \sqrt{\tfrac{1}{\mu_j}+\sigma^2},
\endaligned\end{equation}
with the removable value $P(0)=\alpha+\sum_{j<n}\mu_j$, and
\begin{equation}\label{eqn-phitheta}\aligned
\phi_j(\sigma) = \int_0^{\sigma}\frac{d\tau}{\bigl(\tfrac{1}{\mu_j}+\tau^2\bigr)\sqrt{P(\tau)}},
\quad\quad
\theta(\sigma) = \sum_{j=1}^{n-1}\phi_j(\sigma) + \Arg\Bigl(\sigma + \sqrt{-1}\,P(\sigma)^{-1/2}\Bigr).
\endaligned\end{equation}
where $\Arg$ is the continuous branch of the argument with values in $(0,\pi)$.
Define $F: \mathbb R^{n-1}\times\mathbb R \to \mathbb R^{2n+1}$ by
\begin{equation}\label{eqn-jlt}\aligned
x_j =& \ 2t_j\, r_j(\sigma)\cos\phi_j(\sigma), \quad\quad
y_j = -2t_j\, r_j(\sigma)\sin\phi_j(\sigma), \quad\quad j = 1, \cdot\cdot\cdot, n-1, \\
x_n =& \ \sigma^2 - |t|^2, \quad\quad\quad\quad\quad\ \
y_n = \frac{2\theta(\sigma)}{\alpha}, \quad\quad\quad |t|^2 := \sum_{j<n}t_j^2, \\
z =& \ -\frac{\theta(\sigma)}{\alpha}\bigl(|t|^2+\sigma^2\bigr)
+ \frac{4}{\alpha}\int_0^{\sigma}\tau\,\theta(\tau)\, d\tau .
\endaligned\end{equation}

\begin{pro}\label{pro-jlt}
The immersion \eqref{eqn-jlt} is a complete embedded Legendrian translating soliton with
$a = (0, \cdot\cdot\cdot, 0, 2\alpha)$, $b = 0$ and $c = 0$, that is, with
$V_0 = 2\alpha\,\p/\p x_n - \alpha\, y_n\,\p/\p z$. Its Legendrian angle is
$\theta(\sigma)$, which takes values in the interval
$\bigl(\sum_j\overline\phi_j, \ \pi - \sum_j\overline\phi_j\bigr)$, where
$\overline\phi_j := \lim_{\sigma\to\infty}\phi_j(\sigma)$ and
$\sum_j\overline\phi_j<\tfrac{\pi}{2}$. In particular its oscillation
$\pi - 2\sum_j\overline\phi_j$ can be made arbitrarily small.
\end{pro}

\begin{proof}
The functions \eqref{eqn-PQ}--\eqref{eqn-phitheta} satisfy the two identities
\begin{equation}\label{eqn-jltode}\aligned
r_j^2\,\phi_j' = \frac{1}{\sqrt{P}}, \quad\quad
\theta' = -\frac{\alpha}{\sqrt{P}},
\endaligned\end{equation}
the first being immediate from \eqref{eqn-PQ}--\eqref{eqn-phitheta} and the second
following by differentiating $\theta$. Substituting \eqref{eqn-LeM2} into the
differentials of \eqref{eqn-jlt} and using \eqref{eqn-jltode}, the $\xi$-components
cancel: in the $t_j$-direction the coefficient of $\xi$ is
$t_jr_j^2\cos\phi_j\sin\phi_j - t_jr_j^2\sin\phi_j\cos\phi_j = 0$, while in the
$\sigma$-direction it equals
\begin{equation*}\aligned
-|t|^2\left(\frac{1}{\sqrt{P}} + \frac{\theta'}{\alpha}\right) = 0 .
\endaligned\end{equation*}
Hence $F$ is Legendrian, and
\begin{equation}\label{eqn-jltframe}\aligned
F_*\frac{\p}{\p t_j} = r_j\bigl(\cos\phi_j\, E_j + \sin\phi_j\, E_{n+j}\bigr) - t_j\,E_n ,
\quad\quad
F_*\frac{\p}{\p\sigma} = \sigma\, E_n - \frac{\theta'}{\alpha}\,E_{2n} + \cdot\cdot\cdot,
\endaligned\end{equation}
the omitted terms involving only $E_j$ and $E_{n+j}$ with $j<n$. By \eqref{eqn-LeM2},
\begin{equation*}\aligned
V_0 = 2\alpha\Bigl(\tfrac{1}{2}E_n - \tfrac{1}{4}y_n\xi\Bigr) - \alpha y_n\cdot\tfrac{1}{2}\xi
= \alpha E_n - \alpha y_n\,\xi = \alpha E_n - 2\theta\,\xi ,
\endaligned\end{equation*}
so $\eta(V_0) = -2\theta$, the first condition in \eqref{eqn-criterion}. For the second,
\eqref{eqn-phiframe} and \eqref{eqn-jltframe} give
$\la V_0, \Phi F_*\p_{t_j}\ra = \alpha\la E_n, \Phi F_*\p_{t_j}\ra = 0 = \p_{t_j}(\theta)$,
since $\Phi F_*\p_{t_j}$ involves only $E_j$, $E_{n+j}$ $(j<n)$ and $E_{2n}$; and
\begin{equation*}\aligned
\la V_0, \Phi F_*\frac{\p}{\p\sigma}\ra
= \alpha\la E_n, \ \sigma E_{2n} + \frac{\theta'}{\alpha}E_n + \cdot\cdot\cdot\ra
= \theta' = \p_\sigma(\theta) .
\endaligned\end{equation*}
That $\theta(\sigma)$ is the Legendrian angle follows from Remark \ref{rem-angle}, using
\eqref{eqn-jltframe} together with \eqref{eqn-phitheta} and \eqref{eqn-jltode}.
Proposition \ref{pro-criterion} therefore applies. The stated range of $\theta$, together with completeness and
embeddedness, follows from \eqref{eqn-PQ}--\eqref{eqn-phitheta} as in
\cite[Corollary I]{JLT10}, where the corresponding constants $\overline\phi_j$ are shown
to be prescribable arbitrarily subject to $\sum_j\overline\phi_j<\tfrac{\pi}{2}$.
\end{proof}

\begin{rem}
The three families are related to known Lagrangian translating solitons of $\mathbb C^n$:
the profile of \eqref{eqn-grim} is the grim reaper, \eqref{eqn-hs} is modelled on an
example of Castro--Lerma \cite{CL12}, and the functions \eqref{eqn-PQ}--\eqref{eqn-phitheta}
are those of Joyce--Lee--Tsui \cite{JLT10}. The precise relationship, and its consequences
for the Legendrian theory, will be taken up elsewhere.
\end{rem}

\subsection{Neither hypothesis may be omitted}\label{ssec-necessity}

The action of $U(n)$ on $\mathbb R^{2n+1}$ preserves $(\eta, \overline g, \Phi)$ and
carries Legendrian translating solitons to Legendrian translating solitons, shifting
$\theta$ by a constant and adjusting $c$ accordingly; indeed $c$ enters $\theta$ additively
by Remark \ref{rem-affine}. We may therefore normalise $\theta$ by an additive constant.

\begin{pro}\label{pro-sharp}
The two pinching hypotheses of Theorem \ref{thm-1} are independent, and neither of them
may be omitted:
\begin{itemize}
\item[(i)] The family \eqref{eqn-grim} consists of complete non-planar Legendrian
translating solitons satisfying $|H|^2 \geq \e|B|^2$ with $\e = 1$, the largest possible
value. Hence the pinching condition on $|H|^2$, even with the optimal constant, does not
by itself imply rigidity, and the hypothesis $\cos\theta \geq \d>0$ cannot be omitted.

\item[(ii)] Let $n\geq2$. For every $\d<1$, the family \eqref{eqn-jlt} contains complete non-planar
Legendrian translating solitons satisfying $\cos\theta \geq \d$. Hence the almost
calibrated hypothesis does not by itself imply rigidity, and the condition
$|H|^2 \geq \e|B|^2$ with $\e>1-\d$ cannot be omitted.
\end{itemize}
\end{pro}

\begin{proof}
(i) By \eqref{eqn-grimdata} we have $|H|^2 = |B|^2$ at every point, so that
$|H|^2 \geq \e|B|^2$ holds with $\e = 1$, which is the largest constant this family admits. Since $H \neq 0$, the submanifold is not an affine $n$-plane.
Note that $\inf\cos\theta = 0$, so $\cos\theta \geq \d>0$ fails; this is consistent with
Theorem \ref{thm-1}, since $\e>1-\d$ would force $\d>0$.

(ii) Write $2\rho := \pi - 2\sum_j\overline\phi_j$ for the oscillation of $\theta$ in
\eqref{eqn-jlt}, and normalise $\theta$ so that it takes values in $(-\rho, \rho)$; then
$\cos\theta \geq \cos\rho =: \d$. By Proposition \ref{pro-jlt} the constants
$\overline\phi_j$ may be prescribed arbitrarily subject to
$\sum_j\overline\phi_j<\tfrac{\pi}{2}$, so $\rho$ may be taken as small as we please and
$\d$ as close to $1$ as we please. These submanifolds have $H \neq 0$ and are therefore
not affine $n$-planes.
\end{proof}

\begin{rem}
Proposition \ref{pro-sharp} (ii) determines, indirectly, how badly the pinching condition
must fail on the family \eqref{eqn-jlt}: being complete, non-planar and almost calibrated
with constant $\d$, these submanifolds must satisfy $\inf |H|^2/|B|^2 \leq 1-\d$ by
Theorem \ref{thm-1}. Numerical evaluation for $n = 2$ confirms this with a considerable
margin; for instance $\mu_1 = 1$ and $\alpha = 0.01$ give $\d \approx 0.99221$ and
$\inf |H|^2/|B|^2 \approx 2.4875\times 10^{-5}$, against the bound
$1-\d \approx 7.8\times 10^{-3}$.
\end{rem}

\begin{rem}
None of the three families is an entire graph over the $x$-plane. Indeed, for
\eqref{eqn-grim} the image lies in the slab $|x_1|<\pi/\alpha$; for \eqref{eqn-hs} one has
$x_1 = s^2 \geq 0$ and $x_2$ is $2\pi$-periodic in $\psi$; and in \eqref{eqn-jlt} the
functions $r_j$ are even and $\phi_j$ are odd in $\sigma$, so that all the
$x$-coordinates are even in $\sigma$. Within the graphical class the situation is different: non-planar entire examples with
$\cos\theta\equiv1$ do exist, but they are minimal. For $n=3$ the function
$u = x_1^3-3x_1x_2^2$ is homogeneous of degree three, so that
$F=(x,\, Du,\, u-\tfrac12 x\cdot Du)$ is a complete entire Legendrian graph; the
eigenvalues of $D^2u$ are $\pm6\sqrt{x_1^2+x_2^2}$ and $0$, whence $\theta\equiv0$ and
$H\equiv0$, and taking $V_0 = 2\p/\p x_3 - y_3\,\p/\p z$, which is tangent along this
graph, gives $H-2\theta\xi = 0 = V_0^{N}$. We therefore leave open whether a
\emph{non-minimal} entire graphic Legendrian translating soliton with
$\cos\theta\geq\d>0$ exists.
\end{rem}

\vskip12pt

\noindent{\bf Acknowledgements} The first author is partially supported by the Startup
Foundation for Advanced Talents of the Shanghai Institute for Mathematics and
Interdisciplinary Sciences (No. 2302-SRFP-2024-0049). The second author is partially
supported by the National Natural Science Foundation of China (No. 12471050). The third
author is partially supported by the National Natural Science Foundation of China
(No. 12601100).

\vskip12pt

\section*{Declaration statements}

\noindent{\bf Data availability} Data sharing not applicable to this article as no
datasets were generated or analysed during the current study.

\vskip12pt

\noindent{\bf Conflict of interest} The authors have no financial or personal
relationships with other people or organisations that could inappropriately influence
the submitted work; there is no professional or other personal interest of any nature
or kind in any product, service and/or company that could be construed as influencing
the position presented in, or the review of, the manuscript entitled ``Rigidity of
Legendrian translating solitons''.

\vskip12pt

\noindent{\bf Ethics approval} The manuscript has not been submitted to more than one
journal for simultaneous consideration. The submitted work is original and has not
been published elsewhere in any form or language (partially or in full).

\end{document}